\documentclass[12pt,reqno]{amsart}
\usepackage{iftex}
\ifPDFTeX
  \usepackage{CJKutf8}
\else
  \usepackage[UTF8,scheme=plain,fontset=fandol]{ctex}
\fi
\usepackage{mathrsfs}
\usepackage[colorlinks,
            linkcolor=cyan,
            anchorcolor=cyan,
            citecolor=cyan
            ]{hyperref}
\usepackage{txfonts}
\usepackage{amscd}
\usepackage{cite}
\usepackage{epsfig}
\usepackage{verbatim}
\usepackage{mathdots}
\usepackage{amssymb}
\usepackage{mathtools}
\usepackage{amsfonts}
\usepackage{amsbsy}
 \usepackage{graphicx}
 \usepackage{bm}
 \usepackage{epstopdf}
 \usepackage{latexsym,amsmath,amssymb,amsthm,amsfonts,arydshln,enumerate,graphicx}
 \usepackage[usenames]{color} 
\usepackage{cancel}
 \numberwithin{equation}{section}
 
\newtheorem{genericthm}{Theorem} 

\newtheorem{prop}{Proposition}[section]
\newtheorem{lem}[prop]{Lemma}

\newtheorem{defi}{Definition}[section]
\newtheorem{shareddefi}[prop]{Definition}

\newtheorem{thm}[prop]{Theorem}

\newtheorem{rem}[prop]{Remark}

\ifPDFTeX\else
\fi
\begin{document}
\ifPDFTeX\begin{CJK*}{UTF8}{gbsn}\fi
\begin{sloppypar}
\baselineskip=17pt
\title{Spectrality of Moran measures with three digits in $\mathbb{R}^{2}$}
\author{Meng-Meng Zhang}
\address{}
\email{}

\date{\today}
\keywords {Moran measures; Spectrality; Orthonormal basis.}
\subjclass[2010]{Primary 28A80,28A25; Secondary 28C15.}
\thanks{$^{\mathbf{*}}$Corresponding author}
\begin{abstract}
Let $p_n,q_n,a_n,b_n$ be positive integers, and let $M_n=\operatorname{diag}(p_n,q_n)$ and $D_n=\{(0,0)^{\mathrm{T}},(a_n,0)^{\mathrm{T}},(0,b_n)^{\mathrm{T}}\}$. Assume that there exist finite constants $U,V,A_0,B_0>0$, independent of $n$, such that
\[
1\le a_n<p_n\le U,\qquad 1\le b_n<q_n\le V,\qquad
 a_n\le A_0,\qquad b_n\le B_0\qquad(n\ge1).
\]
In this paper, we show that the associated Moran measure 
  \begin{equation*}
  \mu_{\{M_n\},\{D_n\}}=\delta_{M_1^{-1}D_1}*\delta_{(M_2M_1)^{-1}D_2}*\cdots *\delta_{(M_nM_{n-1}\cdots M_1)^{-1}D_n}*\ldots
  \end{equation*}
is a spectral measure if and only if $(k_i-k_j)(\tilde{k}_i-\tilde{k}_j)>0$ for all $i\neq j\geqslant 1$, where
$k_n=v_3(p_1\cdots p_n/(3a_n))$ and
$\tilde k_n=v_3(q_1\cdots q_n/(3b_n))$.
Here $v_3$ is the $3$-adic valuation on nonzero rational numbers, defined by $v_3(u/v)=v_3(u)-v_3(v)$.
\end{abstract}

\maketitle
\section{\bf Introduction\label{sect.1}}
 	
For a Borel probability measure $\mu$ on $\mathbb{R}^n$, a basic problem in Fourier analysis is whether there exists a countable set $\Lambda\subset\mathbb{R}^n$ such that the set of exponential functions $E_\Lambda:=\big\{e^{2\pi i \langle\lambda,x\rangle}\big\}_{\lambda\in \Lambda}$ forms an orthogonal basis of $L^2(\mu)$, where  $\langle \cdot, \cdot\rangle$ is the standard inner product on $\mathbb{R}^n$.
	If there exists such a set $\Lambda$, then the measure $\mu$ is called a {\it spectral measure}, and $\Lambda$  is called a {\it spectrum} of $\mu$.
	For the special case that the spectral measure $\mu$ is the restriction of the Lebesgue measure on a bounded Borel subset $\Omega$, we call $\Omega$ a {\it spectral set}.
		 For $M_n=\operatorname{diag}(p_n,q_n)$ and $D_n=\{(0,0)^{\mathrm{T}},(a_n,0)^{\mathrm{T}},(0,b_n)^{\mathrm{T}}\}$, we consider the Moran probability measure $\mu$ defined by
		\begin{equation}\label{1.1}
			\mu=\mu_{\{M_n\},\{D_n\}}=\delta_{M_1^{-1} D_1}*\delta_{M_1^{-1}M_2^{-1} D_2}*\cdots*\delta_{M_1^{-1}\cdots M_n^{-1} D_n}*\cdots
		\end{equation}

Throughout this paper, whenever we consider the planar Moran measure
\eqref{1.1}, the parameters $p_n,q_n,a_n,b_n$ are positive integers.
We impose the following standing assumptions: there exist finite constants
$U,V,A_0,B_0>0$, independent of $n$, such that
\begin{equation}\label{pre:assumptions}
1\le a_n<p_n\le U,\qquad 1\le b_n<q_n\le V,\qquad
 a_n\le A_0,\qquad b_n\le B_0\qquad(n\ge1).
\end{equation}
In particular, $p_n,q_n\ge2$. These assumptions apply to the necessity
and sufficiency arguments below, including all normalized tail measures.
The one-dimensional model in Section~\ref{sect.jumping} is specified
separately and retains the assumptions stated there.

		\section{Preliminaries\label{sect.3}}
		
		In this section, we introduce notation and basic definitions for Moran-type Bernoulli convolutions.
For a nonempty finite set $F\subset\mathbb R^d$, write
$\delta_F=(\#F)^{-1}\sum_{x\in F}\delta_x$, where $\delta_x$ is the Dirac measure at $x$.
The notation $\|\cdot\|$ denotes the Euclidean norm.
		
		We define the Fourier transform of a Borel probability measure $\mu$ on $\mathbb{R}^2$ by $$\widehat{\mu}(\xi)=\int_{\mathbb{R}^2} e^{2\pi i\langle x,\xi\rangle }d\mu(x),  \  \xi\in\mathbb{R}^2.$$
		and$$m_D(x)=\frac{1}{\#D} \sum\limits_{d\in D} e^{2\pi i\langle d,x \rangle } \ x\in\mathbb{R}^2.$$						
		The mask of $D_n$ is$$ m_{D_n}(\xi)=\frac{1}{\#D_n}\sum_{d\in D_n}{e^{2\pi i\langle d,{\xi}\rangle}}=\frac{1+e^{2\pi i a_n\xi_1}+e^{2\pi i b_n\xi_2}}{3} $$for  $\xi=(\xi_1,\xi_2)^{\mathrm{T}}  \in \mathbb{R}^2$.
		Let
		\begin{equation}\label{2.1}
			\hat{\mu}_{\{M_n\},\{D_n\}}(\xi)=\int_{\mathbb{R}^2} e^{2\pi i\langle x,\xi\rangle }d\mu_{\{M_n\},\{D_n\}}(x)=\prod_{n=1}^\infty m_{D_n}({M_1}^{-{1}} \cdots {M_n}^{-{1}} \xi),\quad \xi\in\mathbb{R}^2.
		\end{equation}
		For any function $f$ defined on $\mathbb{R}^2$, let $\mathcal{Z}(f)=\{\xi\in \mathbb{R}^2: f(\xi)=0\}$.
		The displayed formula for the mask gives 
		\begin{equation}\label{2.2}\mathcal{Z}(m_{D_n})=\left\{\begin{pmatrix}
			\frac{3z_1+1}{3a_n}\\ \frac{3z_2+2}{3b_n}
		\end{pmatrix},\begin{pmatrix}
		\frac{3z_1+2}{3a_n}\\ \frac{3z_2+1}{3b_n}
		\end{pmatrix}:z_1,z_2\in\mathbb Z\right\}.\end{equation}		
		Then
\begin{equation}\label{2.3}
\begin{split}
\mathcal Z(\hat\mu_{\{M_n\},\{D_n\}})
 &=\bigcup_{n\ge1}M_1\cdots M_n\mathcal Z(m_{D_n})\\
 &=\bigcup_{n\ge1}\operatorname{diag}\!\left(
 \frac{p_1\cdots p_n}{3a_n},\frac{q_1\cdots q_n}{3b_n}\right)
 \left(\{\pm(1,-1)^{\mathrm{T}}\}+3\mathbb Z^2\right).
\end{split}
\end{equation}
The two integer coordinates in $\mathbb Z^2$ are independent.
Indeed, bounded digits and $p_n,q_n\ge2$ give
$\sum_n|1-m_{D_n}(M_1^{-1}\cdots M_n^{-1}\xi)|<\infty$
locally uniformly in $\xi$. Thus the infinite product can vanish only
when one of its factors vanishes. The same argument applies after finitely
many convolution factors have been removed.

Let $\Lambda$ be a spectrum of $\mu$, translated so that $0\in\Lambda$.
Orthogonality is equivalent to
$(\Lambda-\Lambda)\setminus\{0\}\subset\mathcal Z(\hat\mu)$.
In particular, $\Lambda\setminus\{0\}\subset\mathcal Z(\hat\mu)$.
For a nonzero rational number, use
$v_3(u/v)=v_3(u)-v_3(v)$, and set
\[
 k_n=v_3\!\left(\frac{p_1\cdots p_n}{3a_n}\right),\qquad
 \tilde k_n=v_3\!\left(\frac{q_1\cdots q_n}{3b_n}\right).
\]

\begin{lem}\label{original:common-minimum}
Let $\mu$ be defined by \eqref{1.1} under the standing assumptions \eqref{pre:assumptions}. If $\Lambda$ is a spectrum of $\mu$ with $0\in\Lambda$,
then, for every $n\ge1$,
\[
 \Lambda\cap M_1\cdots M_n\mathcal Z(m_{D_n})\ne\varnothing.
\]
Moreover, there exists an index $t$ such that
\[
 k_t=\min_{n\ge1}k_n,\qquad
 \tilde k_t=\min_{n\ge1}\tilde k_n.
\]
At this stage uniqueness of the minimizing index is not asserted.
\end{lem}
\begin{proof}
As in \eqref{e2.3}--\eqref{e2.5}, write
$\eta_n=\delta_{M_1^{-1}\cdots M_n^{-1}D_n}$ and
$\omega_n=\mathop{*}_{k\ne n}\eta_k$, so that $\mu=\eta_n*\omega_n$.
Suppose that the claimed intersection is empty for some $n_0$.
Put $c_0=0$,
$c_1=M_1^{-1}\cdots M_{n_0}^{-1}(a_{n_0},0)^{\mathrm{T}}$, and
$c_2=M_1^{-1}\cdots M_{n_0}^{-1}(0,b_{n_0})^{\mathrm{T}}$.
Define the function
$f_{n_0}=\chi_{\{c_0\}}-\chi_{\{c_1\}}\in L^2(\eta_{n_0})$.
To define its convolution as a function in $L^2(\mu)$, let
\[
 \nu_r=\delta_{c_r}*\omega_{n_0},\qquad
 h_r=\frac{d\nu_r}{d\mu},\qquad
 F=\frac{h_0-h_1}{3}.
\]
These densities exist because
$\mu=(\nu_0+\nu_1+\nu_2)/3$ and $\nu_r\le3\mu$.
Thus $0\le h_r\le3$ almost everywhere, $|F|\le1$, and $F\in L^2(\mu)$.
Equivalently, $F\,d\mu=(f_{n_0}\,d\eta_{n_0})*\omega_{n_0}$.
This definition does not require disjoint translated supports.
Compact support gives
\[
 \int x_1F(x)\,d\mu(x)
 =\frac13\left(\int x_1\,d\nu_0-\int x_1\,d\nu_1\right)
 =-\frac{a_{n_0}}{3p_1\cdots p_{n_0}}\ne0.
\]
Consequently $F$ is not the zero element of $L^2(\mu)$.
For every $\lambda\in\Lambda$ we now have, by the definition of $F$,
\begin{equation}
 \langle F,e_\lambda\rangle_{L^2(\mu)}
 =\frac{1-e^{-2\pi i\langle c_1,\lambda\rangle}}3
   \widehat\omega_{n_0}(-\lambda).
\end{equation}
If $\lambda\ne0$, orthogonality and the assumed empty intersection imply
$\hat\mu(\lambda)=0$ and $\hat\eta_{n_0}(\lambda)\ne0$, hence
$\hat\omega_{n_0}(-\lambda)=0$. For $\lambda=0$ the first factor is zero.
Thus $F$ is orthogonal to the whole basis $E_\Lambda$, contradicting $F\ne0$.

We next prove the common-minimum assertion. Boundedness of $a_n,b_n$
implies that $k_n,\tilde k_n$ are integer sequences bounded below.
Choose $i,m$ such that $k_i=\min_n k_n$ and
$\tilde k_m=\min_n\tilde k_n$. If either index already minimizes both
coordinates, there is nothing to prove. Otherwise
$k_i<k_m$ and $\tilde k_m<\tilde k_i$.
By the first part choose actual spectral points
\[
 \lambda_i\in\Lambda\cap M_1\cdots M_i\mathcal Z(m_{D_i}),\qquad
 \lambda_m\in\Lambda\cap M_1\cdots M_m\mathcal Z(m_{D_m}).
\]
Formula \eqref{2.3} gives their coordinate orders
$(k_i,\tilde k_i)$ and $(k_m,\tilde k_m)$, respectively.
Since $v_3(u-v)=\min\{v_3(u),v_3(v)\}$ when the two orders differ,
\[
 v_3((\lambda_i-\lambda_m)^{(1)})=k_i,\qquad
 v_3((\lambda_i-\lambda_m)^{(2)})=\tilde k_m.
\]
The points are distinct, so orthogonality and \eqref{2.3} place their
difference in $M_1\cdots M_t\mathcal Z(m_{D_t})$ for some $t$.
It follows that $k_t=k_i$ and $\tilde k_t=\tilde k_m$, as required.
Here superscripts $(1),(2)$ denote coordinates. For a set $E\subseteq\mathbb R^2$,
write $E^{(r)}=\{x^{(r)}:x\in E\}$ for its $r$th coordinate projection, $r=1,2$.
Both arguments remain valid for a spectral convolution with any finite
set of factors $\eta_n$ removed: restrict the indices to the remaining
ones and retain their original products $M_1\cdots M_n$.
\end{proof}

\begin{defi}
   	Let $M\in M_n(\mathbb{Z})$ be an expansive integer matrix, and let $D,L\subset\mathbb{Z}^n$ be two finite digit sets with $\#D=\#L.$ We say that $(M,D,L)$ forms a Hadamard triple (or $(M^{-1}D,L)$) forms a compatible pair if the matrix
   	$$H=\frac1{\sqrt{\#D}}\left(e^{2\pi i\langle M^{-1}d,l\rangle}\right)_{d\in D,l\in L}$$
   	is unitary, i.e., $H^*H=I$ , where $I$ is a $\#D\times\#D$ identity matrix.
   	\end{defi}

   	The following finite-dimensional criterion is the multivariate version of \cite[Proposition~2.2]{DL1}; its proof is included for completeness.
   	\begin{lem}
   	Let $M\in M_n(\mathbb{Z})$ be an expansive integer matrix, and let $D,L\subset\mathbb{Z}^n$ be two finite digit sets with the same cardinality. Then the following statements are equivalent:
   	\begin{enumerate}
   	\item[$\mathrm{(i)}$] $(M,D,L)$ is a Hadamard triple.
   	\item[$\mathrm{(ii)}$] $m_{M^{-1}D}(l-l^{'})=0$ for any distinct $l,l^{'}\in L$.
   	\item[$\mathrm{(iii)}$] $(\delta_{M^{-1}D},L)$ is a spectral pair.
   	\end{enumerate} 
   	\end{lem}
\begin{proof}
The $(l,l')$ entry of $H^*H$ is $m_{M^{-1}D}(l'-l)$, and every diagonal entry equals $1$. Hence (i) and (ii) are equivalent. These entries are also the inner products of the corresponding exponentials in $L^2(\delta_{M^{-1}D})$. Since this space has dimension $\#D=\#L$, orthonormality is equivalent to being an orthonormal basis. This proves (iii).
\end{proof}

   Let $Q_{\Lambda}\left(\xi\right)=\sum_{\lambda \in \Lambda}\left|\hat{\mu}\left(\xi+\lambda\right)\right|^{2}$. The following lemma is often used to check whether $\Lambda$ is a spectrum of the measure $\mu$.
   
    \begin{lem}\label{original:Q}\cite{DHLau2014}
   Let $\mu$ be a Borel probability measure with compact support on $\mathbb{R}^{n}$, and let $\Lambda\subset\mathbb{R}^{n}$ be a countable subset. Then
       \begin{enumerate}
       \item[$\mathrm{(i)}$]  $\Lambda$ is an orthonormal set of $\mu$ if and only if $Q_{\Lambda}\left(\xi\right)\ \le 1$ for $\xi\in\mathbb{R}^{n}$;
     	\item[$\mathrm{(ii)}$] $\Lambda$  is a spectrum of $\mu$ if and only if $Q_{\Lambda}\left(\xi\right)\equiv 1$ for $\xi\in\mathbb{R}^{n}$;
     	\item[$\mathrm{(iii)}$] If $\Lambda$ is an orthonormal set of $\mu$, then $Q_{\Lambda}\left(\xi\right)$ is an entire function.
       \end{enumerate}	
   \end{lem}

 \begin{lem}[{\cite[Lemma~2.2]{DHLau2014}}]
 Let $\mu=\mu_1*\mu_2$ be the convolution of two probability measures $\mu_1$ and $\mu_2$, and they are not Dirac measures. Suppose that $\Lambda$ is an orthogonal set of $\mu_1$, then $\Lambda$ is also an orthogonal set of $\mu$, but cannot be a spectrum of $\mu$.
 \end{lem}  		
   		
 For $n\geqslant1$, define 
 \begin{equation}\label{e2.3}
 \eta_n=\delta_{(M_nM_{n-1}\cdots M_1)^{-1}D_n},
 \end{equation}
 and 
 \begin{equation}\label{e2.5}
 \omega_n=\mathop{*}_{\substack{j\ge1\\j\ne n}}\eta_j
=\mathop{*}_{\substack{j\ge1\\j\ne n}}
\delta_{(M_jM_{j-1}\cdots M_1)^{-1}D_j}.
 \end{equation} 
 Then $\mu_{\{M_{n}\},\{D_n\}}=\omega_n*\eta_n$.
   		
        \begin{lem}\label{original:difference-hit}
   		Assume that $\Lambda$ is a spectrum of $\mu$ with $0\in\Lambda$, then for any $n\geqslant1$
   		$$
   		\left(\Lambda-\Lambda\right)\cap\mathcal{Z}(\widehat{\delta_{\left(M_nM_{n-1}\cdots M_1\right)^{-1} D_n}})\neq\emptyset.
        $$
         \end{lem}
   		\begin{proof}
   		By Lemma~\ref{original:common-minimum}, choose
$\lambda\in\Lambda\cap\mathcal Z(\hat\eta_n)$.
Since $0\in\Lambda$, $\lambda=\lambda-0\in\Lambda-\Lambda$.
The same conclusion holds after finitely many factors have been removed.
\end{proof} 		
Here we present a lemma that will be crucial later when we study the necessity of Theorem \ref{thm1}.

\begin{lem}\label{original:weights}\cite[cf. Lemma 2.7]{DL1}
Let $p_{i,j}$ be positive numbers such that $\sum_{j=1}^np_{i,j}=1$ and let $q_{i,j}$ be nonnegative numbers such that $\sum_{i=1}^m\max_{1\leq j\leq n}q_{i,j}\leq1$. Then $\sum_{i=1}^m\sum_{j=1}^np_{i,j}q_{i,j}=1$ if and only if $q_{i,1}=\cdots=q_{i,n}$ for $1\leq i\leq m$ and $\sum_{i=1}^mq_{i,1}=1$.
\end{lem}

The global normalization below uses boundedness of the digits; it does not assert the layerwise divisibilities $3a_n\mid p_n$ or $3b_n\mid q_n$.

\begin{prop}\label{original:affine}
Let $\mu$ be a compactly supported Borel probability measure on $\mathbb R^2$, let $L=\operatorname{diag}(\alpha,\beta)$ with $\alpha,\beta\in\mathbb R\setminus\{0\}$, and define $\nu^*(E)=\mu(LE)$ for Borel sets $E$. Then $\nu^*$ is spectral if and only if $\mu$ is spectral. More precisely, a countable set $\Lambda$ is a spectrum of $\mu$ if and only if $\Lambda_\nu=L\Lambda$ is a spectrum of $\nu^*$.
\end{prop}
\begin{proof}
By the definition of $\nu^*$ and the fact that $L$ is diagonal,
$\widehat{\nu^*}(\xi)=\widehat\mu(L^{-1}\xi)$.
For distinct $\lambda,\lambda'\in\Lambda$, we have
\[
\widehat{\nu^*}(L\lambda-L\lambda')
=\widehat\mu(\lambda-\lambda').
\]
Thus orthogonality is preserved. By the definition of $Q$,
\[
Q_{\nu^*,\Lambda_\nu}(\xi)
=\sum_{\lambda\in\Lambda}|\widehat\mu(L^{-1}\xi+\lambda)|^2
=Q_{\mu,\Lambda}(L^{-1}\xi).
\]
Since $L$ is invertible, one side is identically $1$ if and only if the other is. Lemma~\ref{original:Q} proves the claimed correspondence. Conversely, any spectrum $\Lambda_\nu$ of $\nu^*$ gives the spectrum $L^{-1}\Lambda_\nu$ of $\mu$ by the same identity. Therefore $\mu$ is spectral if and only if $\nu^*$ is spectral.
\end{proof}

The preceding proposition allows the global scaling
$L=\operatorname{diag}(\alpha,\beta)$, where
$\alpha=3\operatorname{lcm}\{a_n:n\ge1\}$ and
$\beta=3\operatorname{lcm}\{b_n:n\ge1\}$.
For $\nu^*(E)=\mu(LE)$,
\[
 \hat\nu^*(\xi)=\hat\mu(L^{-1}\xi),\qquad
 \mathcal Z(\hat\nu^*)=L\mathcal Z(\hat\mu)\subset\mathbb Z^2.
\]
This transformed measure is obtained by replacing $M_1$ by $LM_1$
and retaining $M_n$ for $n\ge2$ and all $D_n$.
In these transformed parameters,
\[
 \frac{p_1\cdots p_n}{3a_n}\in\mathbb N,\qquad
 \frac{q_1\cdots q_n}{3b_n}\in\mathbb N.
\]
The first-coordinate orders all increase by the same constant $v_3(\alpha)$,
and the second-coordinate orders by $v_3(\beta)$.
Thus all order differences, minimizing indices, and the conclusion of
Theorem~\ref{thm1} are unchanged. We may use the original symbols for
the transformed parameters. The next reduction leaves each actual factor
$\eta_n$ unchanged and therefore preserves these properties as well.

\begin{lem}
For the measure $\mu$ defined by \eqref{1.1}, there exist two pairs of integer sequences $\{p'_n, a'_n\}_{n=1}^\infty$ and $\{q'_n, b'_n\}_{n=1}^\infty$ such that for $n \geq 1$, we have $\gcd(p'_n, a'_n) = 1$ and $\gcd(q'_n, b'_n) = 1$,  
such that  
\begin{equation}\label{eq:gcd-factor-preservation}
\begin{split}
({p'_1})^{-1} ({p'_2})^{-1} \dots ({p'_n})^{-1} a'_n &= (p_1)^{-1} (p_2)^{-1} \dots (p_n)^{-1} a_n \\
({q'_1})^{-1} ({q'_2})^{-1} \dots ({q'_n})^{-1} b'_n &= (q_1)^{-1} (q_2)^{-1} \dots (q_n)^{-1} b_n
\end{split}
\end{equation}

Furthermore, we have $|p_n'| > |a_n'|$, $|q_n'| > |b_n'|$ when $|p_n| > |a_n|$, $|q_n| > |b_n|$ ($n = 1, 2, \dots$).
Hence, we can rewrite $\mu$ as
$\mu = \delta_{{M'_1}^{-1} D_1'} * \delta_{{M'_1}^{-1} {M'_2}^{-1} D_2'} * \dots * \delta_{{M'_1}^{-1} {M'_2}^{-1} \dots {M'_n}^{-1} D_n'} * \dots,$
where  $$ M_n'=\begin{pmatrix}
 p_n'&0\\
0& q_n'
\end{pmatrix}, \qquad D_n' = \left\{ \begin{pmatrix} 0 \\ 0 \end{pmatrix}, \begin{pmatrix} a_n' \\ 0 \end{pmatrix}, \begin{pmatrix} 0 \\ b_n' \end{pmatrix} \right\}$$.
\end{lem}

\begin{proof}
    
Write $g_0 = 1$ and define $g_n = \gcd(|g_{n-1} p_n|, |a_n|)$, $p_n' = \frac{g_{n-1} p_n}{g_n}$ and $a_n' = \frac{a_n}{g_n}$, in the same way, take $f_0 = 1$, define $f_n = \gcd(|f_{n-1} q_n|, |b_n|)$, $q_n' = \frac{f_{n-1} q_n}{f_n}$ and $b_n' = \frac{b_n}{f_n}$.

It is clear that for any $n \ge 1$, we have $\gcd(p_n', a_n') = 1$ and $\gcd(q_n', b_n') = 1$, and \eqref{eq:gcd-factor-preservation} holds, hence, we have $M_1^{-1} M_2^{-1} \dots M_n^{-1} D_n = M_1'^{-1} M_2'^{-1} \dots M_n'^{-1} D_n'$.

If $|p_n| > |a_n|$, noting $|g_{n-1} p_n| \ge |a_n|$, apparently $|p_n'| > |a_n'|$. Similarly $|q_n'| > |b_n'|$.
\end{proof}

The standing assumptions \eqref{pre:assumptions} remain valid after these reductions, with enlarged bounds if necessary. Indeed, global scaling changes only the first bases. In the gcd reduction, $1\le g_n\le a_n\le A_0$ and $1\le f_n\le b_n\le B_0$, while
$p_n'/a_n'=g_{n-1}p_n/a_n>1$ and $q_n'/b_n'=f_{n-1}q_n/b_n>1$.
Thus the transformed positive integer digits and bases are still uniformly bounded and satisfy $a_n'<p_n'$ and $b_n'<q_n'$. We reuse $U,V,A_0,B_0$ for suitable bounds on the normalized parameters.

By the preceding global scaling and the factor-preserving gcd reduction, we may assume the following additional conditions while retaining the standing assumptions \eqref{pre:assumptions}:
\begin{equation}
\begin{gathered}
p_n, q_n \geq 2, \quad a_n, b_n \geq 1, \quad \gcd(p_n, a_n) = 1, \quad \gcd(q_n, b_n) = 1, \\
\frac{p_1 p_2 \cdots p_n}{3a_n} \in \mathbb{N},  \quad \frac{q_1 q_2 \cdots q_n}{3b_n} \in \mathbb{N}.\quad (n \geq 1),
\end{gathered}
\end{equation}

   	\section{Necessity \label{sect.4}}
   \begin{thm}\label{thm1}
Let $\mu$ be defined by \eqref{1.1} under the standing assumptions \eqref{pre:assumptions}. If $\mu$ is a spectral measure, then $(k_i-k_j)(\tilde{k}_i-\tilde{k}_j)>0$ for all $i\neq j\geqslant 1$.
   \end{thm}
      	   	    	
   By Lemma~\ref{original:common-minimum}, choose a common minimizing
index, denoted by $s_1=t_1$. Thus
$k_{s_1}=\min_n k_n$ and $\tilde k_{t_1}=\min_n\tilde k_n$;
uniqueness will be proved below. There exist
$L_1,L_2\in\mathbb N\setminus3\mathbb Z$ such that
\[
 \frac{p_1\cdots p_{s_1}}{3a_{s_1}}=3^{k_{s_1}}L_1,\qquad
 \frac{q_1\cdots q_{s_1}}{3b_{s_1}}=3^{\tilde k_{t_1}}L_2.
\]
Write $\chi_{s_1}=\eta_{s_1}$, so
$\mu=\chi_{s_1}*\omega_{s_1}$.

For a positive integer $q$, let $E_q=\{(a,b)^{\mathrm{T}}:a,b\in\{0,1,\ldots,q-1\}\}$. Partition $E_3$ into the three disjoint sets $\beta_i=\{l_{i1},l_{i2},l_{i3}\}$, $1\le i\le3$, where
    
    $$l_{11}=\begin{pmatrix}
    0\\0
    \end{pmatrix}, \ \ \    l_{12}=\begin{pmatrix}
    1\\2
    \end{pmatrix}, \ \ \      l_{13}=\begin{pmatrix}
    2\\1
    \end{pmatrix},$$
    
    $$l_{21}=\begin{pmatrix}
    	1\\0
    \end{pmatrix}, \ \ \    l_{22}=\begin{pmatrix}
    	0\\1
    \end{pmatrix}, \ \ \      l_{23}=\begin{pmatrix}
    	2\\2
    \end{pmatrix},$$
    
    $$l_{31}=\begin{pmatrix}
    	2\\0
    \end{pmatrix}, \ \ \    l_{32}=\begin{pmatrix}
    	0\\2
    \end{pmatrix}, \ \ \      l_{33}=\begin{pmatrix}
    	1\\1
    \end{pmatrix}.$$
    
     define $A=\operatorname{diag}[3^{k_{s_1}},3^{\tilde k_{t_1}}]$, $B=\operatorname{diag}[L_1,L_2]$. Normalize $0\in\Lambda$. Then $\Lambda\subset\{0\}\cup\mathcal Z(\hat\mu)\subset A\mathbb Z^2$.Furthermore, we continue to decompose $\Lambda$, we get         
 $$\Lambda\subset\bigcup\limits_{m=0}^{3L_1-1}\bigcup\limits_{n=0}^{3L_2-1}A\left[\begin{pmatrix}
    	m \\ n
    \end{pmatrix}+3B\mathbb{Z}^2\right].$$
    Let $W_{L_1, L_2}=\{(m,n)^{\mathrm{T}}\in\mathbb Z^2:0\le m<L_1,\ 0\le n<L_2\}$, This implies that for any $\lambda\in\Lambda$,
    there exist some $s\in W_{L_1, L_2}$ and $l_{ij}\in E_3(1 \leq i,j\leq 3)$,
    such that
    $$\lambda=A\left(s+Bl_{ij}+3B\gamma\right)$$
    for some $\gamma\in\mathbb{Z}^2$.we define     
   $$\Lambda_{s,l_{ij}}=\left\{\gamma\in\mathbb{Z}^2:A(s+Bl_{ij}+3B\gamma)\in\Lambda \right\}$$
  Hence one has the following decomposition 
\begin{equation}\label{3.2}  \Lambda=\bigcup\limits_{s\in W_{L_1, L_2}}\bigcup\limits_{l_{ij}\in E_3}A \left(s+Bl_{ij}+3B\Lambda_{s,l_{ij}}\right).\end{equation}
 \begin{lem}\label{original:selection}
 	For any $s\in  W_{L_1, L_2}$, choose $l_{i j_i}\in\beta_i$ independently for every pair $(s,i)$, where $i=1,2,3$ and $j_i\in\{1,2,3\}$. The notation $j_i$ suppresses its allowed dependence on $s$. Write
 	\begin{equation}\label{eq:gamma-decomposition}  \Gamma=\bigcup\limits_{s\in W_{L_1, L_2}}\bigcup\limits_{i=1}^3A \left(s+Bl_{i j_i}+3B\Lambda_{s,l_{i j_i}}\right)\end{equation}
 	If $\Lambda$ is a spectrum of $\mu$ with $0\in\Lambda$
 	then $\Gamma$ is a spectrum of $\omega_{s_1}$.
 	\end{lem}
 	\begin{proof}
 		For an empty or singleton $\Gamma$, orthogonality is immediate, but completeness must still be established by Step 2. In Step 1 consider distinct elements of $\Gamma$.
 		
 		\textbf{Step 1.} We prove that $E_{\Gamma}$ is an orthogonal family of $L^2(\omega_{s_1})$.
 			For any $\gamma_1\ne\gamma_2\in\Gamma$, choose representatives
$s,s'\in W_{L_1,L_2}$ and group indices $i,k\in\{1,2,3\}$.
Let $j=j_i(s)$ and $j'=j_k(s')$ be the selected indices of their blocks.
Choose $u_1,u_2\in\mathbb Z^2$ representing these two points:
\[
 \gamma_1=A(s+Bl_{ij}+3Bu_1),\qquad
 \gamma_2=A(s'+Bl_{kj'}+3Bu_2).
\]
If both points belong to the same selected block, then
$\gamma_1-\gamma_2\in3AB\mathbb Z^2$, so
$\hat\chi_{s_1}(\gamma_1-\gamma_2)=1$ and
$\hat\omega_{s_1}(\gamma_1-\gamma_2)=0$.
For the remaining cases:

(a) If $s=s'$ but $i\ne k$, then
$\gamma_1-\gamma_2=AB(l_{ij}-l_{kj'})+3AB(u_1-u_2)$.
 		 We define $\mathcal D_n=\operatorname{diag}(a_n,b_n), $ since $\left\{ \left( \frac{k}{a_{s_1}},\frac{l}{b_{s_1}} \right)^{\mathrm{T}}:k,l\in\mathbb{Z} \right\}$ is the period of $m_{D_{s_1}}$, we can get				
 \begin{align}
 	0=\hat{\mu}_{\{M_n\},\{D_n\}}(\gamma_1-\gamma_2)&=\hat{\chi_{s_1}}(\gamma_1-\gamma_2)\cdotp \hat{\omega_{s_1}}(\gamma_1-\gamma_2)\notag\\
 	&=m_{D_{s_1}}(M_1^{-1}\ldots M_{s_1}^{-1}(\gamma_1-\gamma_2)) \ \hat{\omega_{s_1}}(\gamma_1-\gamma_2)\notag\\
 	&=m_{D_{s_1}} \left( \frac{1}{3} \bigl(AB\mathcal D_{s_1}\bigr)^{-1}(\gamma_1 - \gamma_2) \right)\hat{\omega_{s_1}}(\gamma_1-\gamma_2)\notag\\
 	&=m_{D_{s_1}}\left( \frac{1}{3}\mathcal D_{s_1}^{-1}(l_{ij}- l_{kj'})+\mathcal D_{s_1}^{-1} (u_1-u_2) \right)\hat{\omega_{s_1}}(\gamma_1-\gamma_2)\notag\\
 	&=m_{D_{s_1}}\left( \frac{1}{3}\mathcal D_{s_1}^{-1}(l_{ij}- l_{kj'}) \right)\hat{\omega_{s_1}}(\gamma_1-\gamma_2).
 \end{align}
 	By \eqref{2.2}	and the definition of $\beta_i$, we can conclude that $\frac{1}{3}\mathcal D_{s_1}^{-1}(l_{ij}- l_{kj'})\notin \mathcal{Z}(m_{D_{s_1}})$, hence $\hat{\omega_{s_1}}(\gamma_1-\gamma_2)=0$.

 		(b)If $s \neq s' $, $\gamma_1\in A \left(s+Bl_{ij}+3B\Lambda_{s,l_{ij}}\right)$, $\gamma_2\in A \left(s'+Bl_{kj'}+3B\Lambda_{s',l_{kj'}}\right)$, $\gamma_1-\gamma_2=A(s-s')+AB(l_{ij}-l_{kj'})+3AB(u_1-u_2)$. Assume $ \hat{\omega_{s_1}}(\gamma_1-\gamma_2) \neq 0$, show $\hat{\chi_{s_1}}(\gamma_1-\gamma_2)=0$, we have 
 		$\gamma_1-\gamma_2\in AB(\mathbb{Z}^2\backslash 3\mathbb{Z}^2)\subset AB\mathbb{Z}^2$, since $AB(l_{ij}-l_{kj'})$, $3AB(u_1-u_2)\in AB\mathbb{Z}^2$, this implies $A(s-s')\in AB\mathbb{Z}^2$. It follows that $s-s'\in B\mathbb{Z}^2$, however, $s \neq s' \in W_{L_1, L_2}=\{(m,n)^{\mathrm{T}}:( 0\leq m\leq L_1-1,0\leq n\leq L_2-1)\}$, this implies $s-s' \notin  B\mathbb{Z}^2$, which is a contradiction. Therefore, the assumption does not hold. Hence $\hat{\omega_{s_1}}(\gamma_1-\gamma_2) = 0$. 
 		Therefore, the set $E_{\Gamma}$ is an orthogonal family of $L^2(\omega_{s_1})$.
 			
 	\textbf{Step 2.} Next we prove the completeness of the exponential function system  $E_{\Gamma}=\big\{e^{2\pi i \langle\lambda,x\rangle}\big\}_{\lambda\in \Gamma }$.
 	
 	 Noting that $\Lambda$ is a spectrum of $\mu_{\{M_n\},\{D_n\}}$, from \eqref{3.2} it follows that
 	 $$1= Q_{\mu,\Lambda}(x)=\sum\limits_{s\in  W_{L_1, L_2}} \sum\limits_{i=1}^3 \sum\limits_{j=1}^3 \sum\limits_{\lambda^{'} \in\Lambda_{s,l_{ij}}} \left\arrowvert \hat{\mu}_{\{M_n\},\{D_n\}} \left[ x+A(s+Bl_{ij}+3B\lambda^{'}) \right]   \right\arrowvert^2$$ for all $x\in \mathbb{R}^2$.
 	
 	Noting that the period of $m_{D_{s_1}}(z)$ is $\left\{ \left( \frac{k}{a_{s_1}},\frac{l}{b_{s_1}} \right)^{\mathrm{T}}:k,l\in\mathbb{Z} \right\}$, then the period of $\hat{\chi}_{s_1}$ is $\left\{M_{s_1}\cdots M_1 \left(\frac{k}{a_{s_1}},\frac{l}{b_{s_1}} \right)^{\mathrm{T}}:k,l\in\mathbb{Z} \right\}$, hence, $3AB\lambda^{'}$ is a period of $\hat{\chi}_{s_1}$. By applying it, we have $\hat{\chi}_{s_1}(x+A(s+Bl_{ij}+3B \lambda^{'}))=\hat{\chi}_{s_1}(x+A(s+Bl_{ij}))$. 
 	We get 
 	\begin{align}1 \notag&=Q_{\mu,\Lambda}(x)\\ 
 		&=\sum\limits_{s\in  W_{L_1, L_2}} \sum\limits_{i=1}^3 \sum\limits_{j=1}^3\left\arrowvert \hat{\chi}_{s_1} \left( x+A(s+Bl_{ij}) \right)   \right\arrowvert^2 \cdotp \sum\limits_{\lambda^{'} \in\Lambda_{s,l_{ij}}} \left\arrowvert \hat{\omega}_{s_1} \left( x+A(s+Bl_{ij})+3AB\lambda^{'} \right)   \right\arrowvert^2. \end{align}
 	
 	Now we choose $\xi\in \mathbb{R}^2\backslash \mathbb{Q}^2$, and write
 	$$t_{s,i,j}=\left\arrowvert \hat{\chi}_{s_1} \left( \xi+A(s+Bl_{ij}) \right)   \right\arrowvert^2$$ and $$h_{s,i,j}=\sum\limits_{\lambda^{'} \in\Lambda_{s,l_{ij}}} \left\arrowvert \hat{\omega}_{s_1} \left( \xi+A(s+Bl_{ij})+3AB\lambda^{'} \right) \right\arrowvert^2. $$
 	The preceding identity becomes \begin{equation}\label{original:weighted-one}\sum\limits_{s\in  W_{L_1, L_2}} \sum\limits_{i=1}^3 \sum\limits_{j=1}^3 t_{s,i,j} h_{s,i,j}=1. \end{equation}
 	For fixed $(s,i)$, the three frequencies
$A(s+Bl_{i1}),A(s+Bl_{i2}),A(s+Bl_{i3})$ have all their nonzero
pairwise differences in $\mathcal Z(\hat\chi_{s_1})$, by \eqref{2.2}
and the definition of $\beta_i$.
They therefore form an orthonormal basis for the three-dimensional space
$L^2(\chi_{s_1})$. Lemma~\ref{original:Q} gives
\begin{equation}\label{original:row-sum}
 \sum_{j=1}^3t_{s,i,j}=1.
\end{equation}
Since $\mathcal Z(\hat\chi_{s_1})\subset\mathbb Q^2$ and $A(s+Bl_{ij})\in\mathbb Q^2$, the choice $\xi\notin\mathbb Q^2$ implies $t_{s,i,j}>0$.
 	
Step 1 applies to every independent choice of $j_i$ for every $(s,i)$.
Each individual block is also orthogonal for $\omega_{s_1}$, so its
sum $h_{s,i,j}$ is finite by Lemma~\ref{original:Q}.
Fix $\xi$ and, for each $(s,i)$, choose $j_i$ such that
$h_{s,i,j_i}=\max_{1\le j\le3}h_{s,i,j}$.
For the corresponding $\Gamma$, Step 1 and Lemma~\ref{original:Q} give
\begin{equation}\label{3.6}
 \sum_{s\in W_{L_1,L_2}}\sum_{i=1}^3
 \max_{1\le j\le3}h_{s,i,j}
 =\sum_{s\in W_{L_1,L_2}}\sum_{i=1}^3h_{s,i,j_i}
 =Q_{\omega_{s_1},\Gamma}(\xi)\le1.
\end{equation}
This maximizing choice may depend on $\xi$; it is used only for this
pointwise inequality. Together with
\eqref{original:weighted-one}, \eqref{original:row-sum}, \eqref{3.6} and Lemma~\ref{original:weights}, we have \begin{equation}\label{3.7}
 		\sum\limits_{s\in  W_{L_1, L_2}} \sum\limits_{i=1}^3 h_{s,i,j}=1
 	\end{equation}
 	and
 	\begin{align}\label{original:equal-h1}\sum\limits_{\lambda^{'} \in\Lambda_{s,l_{i1}}} \left\arrowvert \hat{\omega}_{s_1} \left( \xi+A(s+Bl_{i1})+3AB\lambda^{'} \right) \right\arrowvert^2 &=\sum\limits_{\lambda^{'} \in\Lambda_{s,l_{i2}}} \left\arrowvert \hat{\omega}_{s_1} \left( \xi+A(s+Bl_{i2})+3AB\lambda^{'} \right) \right\arrowvert^2 \\\label{original:equal-h2}&=\sum\limits_{\lambda^{'} \in\Lambda_{s,l_{i3}}} \left\arrowvert \hat{\omega}_{s_1} \left( \xi+A(s+Bl_{i3})+3AB\lambda^{'} \right) \right\arrowvert^2.
 	\end{align}
 	Finally, by continuity (Lemma~\ref{original:Q}(iii) applied to
each orthogonal block), \eqref{3.7}, \eqref{original:equal-h1} and
\eqref{original:equal-h2} hold for every $\xi\in\mathbb R^2$.
For any fixed independent choices of $j_i$, the equality of the three
entries in each row and \eqref{3.7} give
$Q_{\omega_{s_1},\Gamma}(\xi)=\sum_{s,i}h_{s,i,j_i}=1$.
Thus $\Gamma$ is a spectrum of $\omega_{s_1}$ by Lemma~\ref{original:Q}.
\end{proof}
 	\begin{lem}\label{lem:spectrum-decomposition}
 		If $\Lambda$ is a spectrum of $\mu$ and $0\in\Lambda$, then the following statements hold.
\begin{enumerate}[\rm(i)]
\item The set $\Lambda$ can be decomposed as in \eqref{3.2} for some $\Lambda_{s,l_{ij}}\subset\mathbb Z^2$.
\item The set $\Gamma=\bigcup\limits_{s\in  W_{L_1, L_2}}\bigcup\limits_{i=1}^3A \left(s+Bl_{i j_i}+3B\Lambda_{s,l_{i j_i}}\right)$ is a spectrum of $\omega_{s_1}$ for any independent choices $j_i\in\{1,2,3\}$ for each $(s,i)$. 
 			\end{enumerate}
\end{lem}
 		\begin{rem}
 			For $v\in\mathbb R^2$, the symbols $v^{(1)}$ and $v^{(2)}$ denote its first and second coordinates, respectively. For a set, the same superscripts denote coordinate projections, as defined above.
 		\end{rem}
 				
 		Now, we are in the place to prove Theorem~\ref{thm1}.
 		
 		\begin{proof}
 			Since $3\nmid L_1$ and the first coordinates in each $\beta_i$ run through $0,1,2$, for every $(s,i)$ there is a unique choice $j_i$ such that the first component of $s+B l_{i j_i}$ belongs to $3\mathbb{Z}$, we then define $\Gamma$ as $\Gamma_1$. Then $\Gamma_1$  is a spectrum of $\omega_{s_1}$. Since $3AB\Lambda_{s,l_{i j_i}}\subseteq3A\mathbb Z^2$ and
$[A(s+B l_{i j_i})]^{(1)}\in3^{k_{s_1}+1}\mathbb Z$, we have
\[
\bigl[3AB\Lambda_{s,l_{i j_i}}+A(s+B l_{i j_i})\bigr]^{(1)}
\subseteq3^{k_{s_1}+1}\mathbb Z.
\]
Taking the union over $(s,i)$ gives $\Gamma_1^{(1)}\subseteq3^{k_{s_1}+1}\mathbb Z$.
 			 That means $v_3(\lambda^{(1)})\ge k_{s_1}+1$ whenever $\lambda\in\Gamma_1$ has nonzero first coordinate. Also $0\in\Gamma_1$, because for $s=0,i=1$ the selected vector is $l_{11}=0$.
 			 
Applying Lemma~\ref{original:difference-hit} to $\omega_{s_1}$,
for every $n\ne s_1$ there exist $\gamma_n,s_n\in\Gamma_1$ such that
\[
 m_{D_n}\bigl(M_1^{-1}\cdots M_n^{-1}(\gamma_n-s_n)\bigr)=0.
\]
Only $\eta_{s_1}$ has been removed; the products in every other $\eta_n$
are unchanged. Hence \eqref{2.2} gives
\[
 \gamma_n-s_n\in
 \operatorname{diag}\!\left(\frac{p_1\cdots p_n}{3a_n},
                           \frac{q_1\cdots q_n}{3b_n}\right)
 \left(\{\pm(1,-1)^{\mathrm{T}}\}+3\mathbb Z^2\right).
\]
In particular, the first coordinate is nonzero and
\[
 k_n=v_3\bigl((\gamma_n-s_n)^{(1)}\bigr)\ge k_{s_1}+1
 \qquad(n\ne s_1),
\]
because differences of first coordinates of $\Gamma_1$ still belong to
$3^{k_{s_1}+1}\mathbb Z$.

Following the same approach, for every $(s,i)$ choose $j_i$ such that
$(s+Bl_{i j_i})^{(2)}\in3\mathbb Z$; this is possible because
$3\nmid L_2$ and each $\beta_i$ contains every second-coordinate residue.
Denote the resulting spectrum of $\omega_{s_1}$ by $\Gamma_2$.
As for $\Gamma_1$, the choice at $s=0,i=1$ gives $0\in\Gamma_2$. Then
\[
 [A(s+Bl_{i j_i})]^{(2)}\in3^{\tilde k_{t_1}+1}\mathbb Z,\qquad
 \lambda^{(2)}\in3^{\tilde k_{t_1}+1}\mathbb Z\quad(\lambda\in\Gamma_2).
\]
The same zero-set argument, retaining $q_1\cdots q_n$, gives
$\tilde k_n\ge\tilde k_{t_1}+1$ for every $n\ne t_1$.
Recall that $s_1=t_1$; thus this common minimizing index is unique in
both coordinates, and its deletion leaves a spectral measure.

Now apply Lemma~\ref{original:common-minimum} to $\omega_{s_1}$ and choose
a common minimizing remaining index $s_2=t_2$.
Repeating the preceding argument gives
$k_{s_1}<k_{s_2}<k_j$ and $\tilde k_{t_1}<\tilde k_{t_2}<\tilde k_j$
for all $j\notin\{s_1,s_2\}$, and $\omega_{s_1,s_2}$ is spectral.
Here $\omega_{s_1,s_2}$ means that the actual factors
$\eta_{s_1},\eta_{s_2}$ are removed, while all other original products
are retained. The same convention applies at every subsequent step.
The zero-set formula, common-minimum argument, and independent selection
proof apply to every such remaining convolution, without requiring it
to be a newly indexed Moran product.

Continuing, we obtain common indices $s_r=t_r$ with both
$k_{s_r}$ and $\tilde k_{t_r}$ strictly increasing. This process exhausts
all indices: if an index $j$ were never selected, then for every $r$,
\[
 k_j>k_{s_r}\ge k_{s_1}+r-1,
\]
which is impossible for a fixed finite integer $k_j$.
Thus every pair of different indices occurs in this common ordering,
and $(k_i-k_j)(\tilde k_i-\tilde k_j)>0$ for $i\ne j$.
In particular, the least indices attaining the two global minima
are equal. This completes the proof.
\end{proof}

\section{Sufficiency \label{sect.suff}}

Throughout this section, the planar Moran measure satisfies the standing assumptions \eqref{pre:assumptions}. The normalization from Section~\ref{sect.3} is used where stated, in addition to these assumptions.
For this section, write $R_n=M_1\cdots M_n$ and
$\mu_n=*_{j=1}^n\delta_{R_j^{-1}D_j}$. Throughout, $\mu_{>n}$ denotes the normalized tail
\[
\mu_{>n}=\delta_{M_{n+1}^{-1}D_{n+1}}*
\delta_{M_{n+1}^{-1}M_{n+2}^{-1}D_{n+2}}*\cdots.
\]
Thus $\widehat\mu(\xi)=\widehat\mu_n(\xi)\widehat\mu_{>n}(R_n^{-1}\xi)$; the factor $R_n^{-1}$ is essential in this convention.

\begin{lem}\label{lem:tail-criterion}
Let $\Lambda_n$ be a spectrum of $\mu_n$ with $\Lambda_n\subseteq\Lambda_{n+1}$. Suppose there exist a strictly increasing sequence $\{n_k\}$ and $\epsilon_0,\delta>0$ such that
\[
|\widehat\mu_{>n_k}(R_{n_k}^{-1}(\xi+\lambda))|>\epsilon_0,
\qquad \lambda\in\Lambda_{n_k},\quad\|\xi\|\le\delta.
\]
Then $\Lambda=\bigcup_{n\ge1}\Lambda_n$ is a spectrum of $\mu$.
\end{lem}
\begin{proof}
Nesting and the convolution identity show that $\Lambda$ is orthogonal for $\mu$. Fix $\|\xi\|<\delta$ and a finite set $F\subset\Lambda$. For sufficiently large $k$, $F\subset\Lambda_{n_k}$. The finite-spectrum identity gives
\[
Q_{\mu,\Lambda}(\xi)\ge
\sum_{\lambda\in F}|\widehat\mu(\xi+\lambda)|^2+
\epsilon_0^2\left(1-\sum_{\lambda\in F}|\widehat\mu_{n_k}(\xi+\lambda)|^2\right).
\]
Letting $k\to\infty$ and then letting $F$ increase to $\Lambda$, using $\mu_{n_k}\Rightarrow\mu$, yields
$Q_{\mu,\Lambda}(\xi)\ge Q_{\mu,\Lambda}(\xi)+\epsilon_0^2(1-Q_{\mu,\Lambda}(\xi))$.
Bessel's inequality implies $Q_{\mu,\Lambda}=1$ on this ball. The analyticity and spectral criterion in Lemma~\ref{original:Q} extend this identity to all of $\mathbb R^2$ and prove the assertion.
\end{proof}

This section addresses the converse of Theorem~\ref{thm1}: under the standing assumptions \eqref{pre:assumptions}, the condition $(k_i-k_j)(\tilde k_i-\tilde k_j)>0$ for all $i\ne j$ implies that $\mu$ is spectral. We first prepare the following lemmas.
 
\begin{lem}\label{lem:common-return}
Let $\mu$ be defined by \eqref{1.1} under the standing assumptions \eqref{pre:assumptions}. Suppose $(k_i-k_j)(\tilde{k}_i-\tilde{k}_j)>0$ for any $i\neq j\geqslant1$, then 
\begin{equation*}
\max\{i\geq n : k_i \leq k_n\}=\max\{j \geq n : \tilde{k}_j \leq \tilde{k}_n\}.
\end{equation*}
\end{lem}
\begin{proof}
 First, both maxima exist. Indeed, put $s_n=v_3(p_1\cdots p_n)$ and $h_n=v_3(a_n)$. The sequence $s_n$ is nondecreasing and $h_n$ is bounded. Since $k_n=s_n-1-h_n$ are distinct integers, $s_n$ cannot remain bounded. Thus $s_n\to\infty$ and $k_n\to\infty$. The same argument applies to $\tilde k_n$.
 Write $\mathfrak{n}_1=\max\left\{i\geqslant n:k_i\leqslant k_n\right\}$ and $\mathfrak{n}_2=\max\{j\geqslant n:\tilde{k}_j\leqslant \tilde{k}_n\}$.By contradiction, w.l.o.g., suppose $\mathfrak{n}_1>\mathfrak{n}_2$, then $\mathfrak n_1>n$, $k_{\mathfrak n_1}<k_n$ and $\tilde k_{\mathfrak n_1}>\tilde k_n$. Therefore $(k_n-k_{\mathfrak{n}_1})(\tilde{k}_n-\tilde{k}_{\mathfrak{n}_1})<0$, contradicting the assumption. Hence the conclusion holds.
\end{proof}

With the assertion above, we denote 
\begin{equation}\label{eq:return-index}
\ell_n:=\max\left\{i\geqslant n:k_i\leqslant k_n\right\}=\max\{j\geqslant n:\tilde{k}_j\leqslant \tilde{k}_n\}
\end{equation}

Let \begin{equation}\label{4.2}\mathcal{I} = \{n : \ell_n = n\}\end{equation}
\begin{lem}\label{lem:return-properties}
Let $k_n$ and $\ell_n$ be defined as above, respectively. Assume the standing assumptions \eqref{pre:assumptions}, $k_i \ne k_j$, $\tilde{k}_i \ne\tilde{k}_j$ for any $j > i \ge 1$, and assume the integer normalization stated in Section~\ref{sect.3}. Then, the following statements hold.
\begin{enumerate}[\rm(i).]
    \item $\#\mathcal{I}=\infty$
    \item There exists a constant $c \ge 0$ such that $n \le \ell_n \le n + c$ for all $n > 0$.
    \item $\ell_n \ge \ell_m$ when $k_n > k_m$.
\end{enumerate}
The same assertions hold with $k_n$ replaced by $\tilde k_n$ and with the corresponding return indices. Under the ordering hypothesis of Lemma~\ref{lem:common-return}, these return indices equal $\ell_n$.
\end{lem}
\begin{proof}
							(ii) Put $s_n=v_3(p_1\cdots p_n)$, $h_n=v_3(a_n)$ and $H=\max_n h_n<\infty$. Then $k_n=s_n-1-h_n$ and $s_n$ is nondecreasing. If $j\ge n$ and $k_j\le k_n$, then $s_j-s_n\le h_j-h_n\le H$. Consequently, for $n\le i\le j$,
							\[
							s_n-H-1\le k_i\le s_n+H-1.
							\]
							There are only $2H+1$ integers in this interval. Since the $k_i$ are distinct, $j-n\le2H$. Thus the maximum defining $\ell_n$ exists and $n\le\ell_n\le n+2H$.

(i) Let $j=\ell_n$. For every $i>j$, maximality gives $k_i>k_n\ge k_j$, hence $\ell_j=j$. Since $\ell_n\ge n$, the set $\mathcal I$ is unbounded and therefore infinite.

(iii) Suppose $k_n>k_m$. If $\ell_m<n$, then $\ell_n\ge n>\ell_m$. Otherwise, $\ell_m\ge n$ and $k_{\ell_m}\le k_m<k_n$, so $\ell_m$ is a candidate in the maximum defining $\ell_n$. Hence $\ell_n\ge\ell_m$.
The second-coordinate assertions follow by replacing $p_n,a_n,k_n$ with $q_n,b_n,\tilde k_n$. A common bound is obtained by taking $c=2\max\{\max_n v_3(a_n),\max_n v_3(b_n)\}$.
\end{proof}

To prove the converse of Theorem~\ref{thm1}, we use the Case A/Case B strategy of \cite{CDLW2024} and establish the required estimates for the present planar model.

(A) If there is an infinite subset $\mathcal{I}_0 \subset \mathcal{I}$ ($\mathcal{I}$ is defined in \eqref{4.2}) such that $\ell_i \leq n$ for any $i \leq n$ and $n \in \mathcal{I}_0$. 

(B) If there are only finitely many $n \in \mathcal{I}$ such that $\ell_i \leq n$ for any $i \leq n$. Then, there is an integer $n_0 > 0$ such that for any $n \in \mathcal{I}$ with $n \geq n_0$, there exists at least one integer $j_n < \ell_n$ satisfying $\ell_{j_n} > \ell_n$.  Let $\mathcal{I}_1 = \{n \in \mathcal{I} : n > n_0\}$.

Fix an integer $c\ge1$ for which $n\le\ell_n\le n+c$ in Lemma~\ref{lem:return-properties}. In Case B, the condition extends from $n\in\mathcal I$ to every sufficiently large $n$: indeed, $\ell_n\in\mathcal I$ and $\ell_{\ell_n}=\ell_n$, so applying (B) at $\ell_n$ gives an index $j_n<\ell_n$ with $\ell_{j_n}>\ell_n$.

For any nonzero integer $n$, we denote by $\theta(n)$ the part of $n$ coprime to $3$, i.e. $\theta(n) = \frac{n}{3^{v_3(n)}}$.

Define
\begin{equation}\label{4.3}
U_n = \begin{pmatrix}
3^{k_n} \theta(p_1 \dots p_{\ell_n}) & 0 \\
0 & 3^{\tilde{k}_n} \theta(q_1 \dots q_{\ell_n})
\end{pmatrix} 
\left\{ \pm 
\begin{pmatrix}
\delta_{1n} \\
\delta_{2n}
\end{pmatrix} 
+ 3\mathbb{Z}^2 \right\}.
\end{equation}
Here $\delta_{1n},\delta_{2n}\in\{-1,1\}$ are chosen so that $$\begin{cases}
\theta(p_{n+1} \dots p_{\ell_n}) \cdot \delta_{1n} \equiv \theta(a_n) \pmod 3 \\
\theta(q_{n+1} \dots q_{\ell_n}) \cdot \delta_{2n} \equiv -\theta(b_n) \pmod 3
\end{cases}$$
 Empty products are understood to equal $1$. The sign in the vector defining $U_n$ is shared by both coordinates, while the two integer coordinates in $\mathbb Z^2$ are independent.
 
 \begin{lem}\label{lem:U-properties}
      Let $k_j$, $\tilde{k}_j$, $\ell_n$ and $U_n$ be defined above, with $\ell_n$ and $U_n$ given by \eqref{eq:return-index} and \eqref{4.3}, respectively. Assume the standing assumptions \eqref{pre:assumptions}, and $(k_i-k_j) \times (\tilde{k}_i-\tilde{k}_j)>0$ for any $j > i \ge 1$ and the integer normalization stated in Section~\ref{sect.3} holds. Then, we have the following statements.

\begin{itemize}
    \item[\text{(i).}] $U_n \subseteq M_1 M_2\cdots M_n\mathcal{Z}(m_{D_n})\subset \mathcal{Z}(\widehat{\mu})$.
    \item[\text{(ii).}] $3^{k_m} \theta(p_1 \dots p_{\ell_m}) \mid 3^{k_n} \theta(p_1 \dots p_{\ell_n})$, and $3^{k_n} \theta(p_1 \dots p_{\ell_n}) (3\mathbb{Z} \pm 1) \pm 3^{k_m} \theta(p_1 \dots p_{\ell_m}) (3\mathbb{Z} \pm 1) \subseteq 3^{k_m} \theta(p_1 \dots p_{\ell_m}) (3\mathbb{Z} \pm 1)$, when $k_n > k_m$.
    \item[\text{(iii).}] \textit{If $m \ge \ell_n$, then $U_n + M_1 M_2 \dots M_m \mathbb{Z}^2 = U_n$.}
\end{itemize}
 \end{lem}
 \begin{proof}(i) From \eqref{2.3}, the definitions of $k_n,\tilde k_n$, and the definition of $\theta(n)$, we have\\
$p_1 \dots p_n = 3^{k_n + 1 + v_3(a_n)} \theta(p_1 \dots p_n)$, $3 a_n = 3 \cdot 3^{v_3(a_n)} \theta(a_n)$, hence $\frac{p_1 \dots p_n}{3 a_n} = \frac{3^{k_n} \theta(p_1 \dots p_n)}{\theta(a_n)}$.\\
we can rewrite $\mathcal{Z}(\widehat{\mu}) $ as 
 \begin{equation}\label{eq:suff-4}   
 \mathcal{Z}(\widehat{\mu}) = \bigcup_{n=1}^{\infty}\begin{pmatrix}
\frac{3^{k_n} \theta(p_1 \dots p_n)}{\theta(a_n)} & 0 \\
\\
0 & \frac{3^{\tilde{k}_n} \theta(q_1 \dots q_n)}{\theta(b_n)}
\end{pmatrix}
\left\{ \pm 
\begin{pmatrix}
3z_1 + 1 \\
\\
3z_2 - 1
\end{pmatrix}
\;:\; z_1,z_2\in\mathbb Z\right\}.
\end{equation}
because $\ell_n \ge n$,we can rewrite
$$U_n= \begin{pmatrix}
\frac{3^{k_n} \theta(p_1 \dots p_n) \theta(p_{n+1} \dots p_{\ell_n}) \theta(a_n)}{\theta(a_n)} & 0 \\
\\
0 & \frac{3^{\tilde{k}_n} \theta(q_1 \dots q_n) \theta(q_{n+1} \dots q_{\ell_n}) \theta(b_n)}{\theta(b_n)}
\end{pmatrix} \left\{ \pm 
\begin{pmatrix}
\delta_{1n} \\
\delta_{2n}
\end{pmatrix} 
+ 3\mathbb{Z}^2 \right\}.$$
The congruences defining $\delta_{1n},\delta_{2n}$ give
\[
\begin{split}
\theta(a_n)\theta(p_{n+1}\cdots p_{\ell_n})\delta_{1n}&\equiv\theta(a_n)^2\equiv1\pmod3,\\
\theta(b_n)\theta(q_{n+1}\cdots q_{\ell_n})\delta_{2n}&\equiv-\theta(b_n)^2\equiv-1\pmod3.
\end{split}
\]
Thus each common sign in $U_n$ produces the corresponding common sign in the zero set, with independent integer coordinates. Hence we have $U_n \subseteq M_1 M_2\cdots M_n\mathcal{Z}(m_{D_n})\subset \mathcal{Z}(\widehat{\mu})$.\\
(ii) when $k_n > k_m$, Lemma~\ref{lem:return-properties}(iii) gives $\ell_n \ge \ell_m$, hence $\theta(p_1 \dots p_{\ell_m}) \mid \theta(p_1 \dots p_{\ell_n})$, we have $3^{k_m} \theta(p_1 \dots p_{\ell_m}) \mid 3^{k_n} \theta(p_1 \dots p_{\ell_n})$. $3^{k_n} \theta(p_1 \dots p_{\ell_n}) (3\mathbb{Z} \pm 1) \pm 3^{k_m} \theta(p_1 \dots p_{\ell_m}) (3\mathbb{Z} \pm 1) \subseteq 3^{k_m} \theta(p_1 \dots p_{\ell_m}) (3\mathbb{Z} \pm 1)$ follows because the quotient of the first scale by the second is an integer divisible by $3$. Here $3\mathbb Z\pm1$ denotes the union of the two residue classes, and set sums use independent integers. Similarly, $3^{\tilde{k}_m} \theta(q_1 \dots q_{\ell_m}) \mid 3^{\tilde{k}_n} \theta(q_1 \dots q_{\ell_n})$.\\
(iii) Let $m\ge\ell_n$. Since $m\ge n$,
\[
 k_m-k_n+1+v_3(a_m)
 =v_3(p_1\cdots p_m)-k_n
 \ge v_3(p_1\cdots p_n)-k_n=1+v_3(a_n)\ge1.
\]
For either fixed sign, the original coordinate calculation therefore gives
$$
\begin{aligned}
& 3^{k_n} \theta(p_1 \dots p_{\ell_n}) (\pm \delta_{1n} + 3\mathbb{Z}) + p_1 \dots p_m \mathbb{Z} \\
= {} & 3^{k_n} \theta(p_1 \dots p_{\ell_n}) \left[ (3\mathbb{Z} \pm \delta_{1n}) + 3^{k_m - k_n + 1 + v_3(a_m)} \theta(p_{\ell_n+1} \dots p_m) \mathbb{Z} \right] \\
\subseteq {} & 3^{k_n} \theta(p_1 \dots p_{\ell_n}) (3\mathbb{Z} \pm \delta_{1n}) \subseteq U_n^{(1)}
\end{aligned}
$$
The calculation for the second diagonal element follows the same approach, using $\tilde k_m-\tilde k_n+1+v_3(b_m)\ge1$. Each coordinate retains its original residue modulo $3$ after division by its scale. Hence the shared sign of the two coordinates is preserved, and $U_n + M_1 M_2 \dots M_m \mathbb{Z}^2 \subseteq U_n$. The reverse inclusion follows by taking the zero translation. This proves the equality, including the case $m=\ell_n$.
 \end{proof}
\begin{lem}\label{lem:finite-spectra}
Let $k_n$, $\tilde{k}_n$, $\ell_n$ and $U_n$ be defined as above,and $(k_i-k_j) \times (\tilde{k}_i-\tilde{k}_j)>0$ for any $j > i \ge 1$ and the normalization in Section~\ref{sect.3} holds.Then, we have the following conclusion.
\begin{itemize}
    \item[\text{(i).}] For any nonempty finite subset $S$ of positive integers and any $c_j \in U_j \ (j \in S)$, we have $\widehat{\mu}\left(\sum_{j \in S} c_j\right) = 0$
    \item[\text{(ii).}] \textit{Let $S$ be a finite nonempty subset of positive integers. Then, $\Delta := \sum_{j \in S} \{\mathbf{0}, c_j, -c_j \}$ is a spectrum (with cardinality $3^{\# S}$) of $*_{j \in S}    \delta_{M_1^{-1} M_2^{-1} \dots M_j^{-1} D_j}$ for any $c_j \in U_j$.}
    \item[\text{(iii).}] \textit{Let $S$ be a finite nonempty subset of positive integers. Assume that $\Lambda \subset \sum_{j \in S} (\{\mathbf{0}\} \cup U_j \cup -U_j)$ is a spectrum of the probability measure $*_{j \in S} \delta_{M_1^{-1} M_2^{-1} \dots M_j^{-1} D_j}$. For any $m \ge \max\{\ell_j : j \in S\}$ and $\lambda \in \Lambda$, we take an integer vector $b_\lambda \in M_1 M_2 \dots M_m \mathbb{Z}^2$ with $b_0 = \mathbf{0}$. Then, the set $\{\lambda + b_\lambda : \lambda \in \Lambda\}$ is also a spectrum of the probability measure $*_{j \in S} \delta_{M_1^{-1} M_2^{-1} \dots M_j^{-1} D_j}$. Furthermore, we have $\{\lambda + b_\lambda : \lambda \in \Lambda\} \subset \sum_{j \in S}(\{\mathbf{0}\} \cup U_j \cup -U_j)$.}
\end{itemize}
\end{lem}
\begin{proof}(i)
Let $S =\{n_1, n_2, \dots, n_s\}$ with $k_{n_1} < k_{n_2} < \dots < k_{n_s}$ (here we do not assume $n_j < n_{j+1}$). By Lemma~\ref{lem:return-properties}(iii), $\ell_{n_1}\le\ell_{n_r}$ for $r>1$. The ordering hypothesis also gives $\tilde k_{n_1}<\tilde k_{n_r}$. Thus, in each coordinate, the scale defining $U_{n_r}$ is an integer multiple of $3$ times the corresponding scale defining $U_{n_1}$. Adding $c_{n_r}$ therefore leaves both residues of $c_{n_1}$ unchanged, with their common sign preserved. By \eqref{4.3}, we obtain 
\begin{equation}\label{eq:suff-5}
\sum_{j \in S} c_j \in 
\begin{pmatrix}
3^{k_{n_1}} \theta(p_1 \dots p_{\ell_{n_1}}) & 0 \\
\\
0 & 3^{\tilde{k}_{n_1}} \theta(q_1 \dots q_{\ell_{n_1}})
\end{pmatrix}
\left\{ \pm 
\begin{pmatrix}
\delta_{1n_1} \\
\\
\delta_{2n_1}
\end{pmatrix}
+ 3\mathbb{Z}^2
\right\}
\end{equation}
hence,we have $\sum_{j \in S} c_j \in U_{n_1} \subset M_1 M_2\cdots M_{n_1}\mathcal{Z}(m_{D_{n_1}})\subset \mathcal{Z}(\widehat{\mu})$.\\

(ii) Suppose $ S = \{n_1, n_2, \cdots, n_s\} $ with $ k_{n_1} < k_{n_2} < \cdots < k_{n_s} $.From  Lemma~\ref{lem:return-properties}(iii), it follows that $ k_i < k_j $ implies $ \ell_i \leq \ell_j $. 
For any $\xi = \sum_{j \in S} \xi_j$ and $\eta = \sum_{j \in S} \eta_j \in \Delta$, 
$\xi_j ,\eta_j \in \{0, c_j, -c_j\}$ and $\xi_j \neq \eta_j$ for at least one $j \in S$, we have 
$\xi - \eta \in \sum_{j \in S} \{0, c_j, -c_j, 2c_j, -2c_j\}$.
Assume $t = \min \{ i : \xi_{n_i} \neq \eta_{n_i}, 1 \le i \le s \}$, That means
$\xi - \eta \in \sum_{i=t}^{s} \{0, c_{n_i}, -c_{n_i}, 2c_{n_i}, -2c_{n_i}\}$. Since $U_j=-U_j$ and $2\equiv-1\pmod3$, multiplication by $2$ reverses the common sign of the two residue coordinates. Hence $\pm c_j,\pm2c_j\in U_j$. The same residue argument as in (i), applied to the nonzero differences, gives 
\begin{equation}\label{eq:suff-6}
\xi - \eta \in U_{n_t} + \sum_{t < i \le s} (\{0\} \cup U_{n_i}) \subset U_{n_t}.
\end{equation}
Every element of $U_{n_t}$ has a nonzero first coordinate, since its first coordinate is a nonzero scale times an integer congruent to $1$ or $-1$ modulo $3$. Thus $\xi-\eta\ne0$ whenever the component choices differ. This proves that all $3^s$ choices give distinct points of $\Delta$.
Because $U_{n_t} \subset  M_1 \cdots M_{n_t} \mathcal{Z}(m_{D_{n_t}} )$, hence  $\xi - \eta$ is a zero of the Fourier transformation of the probability measure $\delta_{{M_1}^{-1} \cdots {M_{n_t}}^{-1} D_{n_t}}$, i.e.$\prod_{j \in S} \widehat{\delta}_{{M_1}^{-1} \cdots {M_j}^{-1} D_j} (\xi - \eta) = 0$.

It is easy to see that the support of the measure $*_{j \in S} \delta_{M_1^{-1}M_2^{-1}\cdots M_j^{-1}D_j}$ has cardinality at most $3^s$. The $3^s$ distinct frequencies just constructed give $3^s$ orthonormal exponentials, whereas the dimension of the corresponding $L^2$ space is at most $3^s$. They therefore form an orthonormal basis. Consequently, $\Delta$ is a spectrum of the measure $ *_{j \in S} \delta_{M_1^{-1}M_2^{-1}\cdots M_j^{-1}D_j}$ and $\#\Delta = 3^s = 3^{\#S}$.\\
(iii)
A period lattice of $\hat{\delta}_{{M_1}^{-1} \cdots {M_j}^{-1} D_j}$ is $\left\{M_j\cdots M_1 \left(\frac{k}{a_j},\frac{l}{b_j} \right)^{\mathrm{T}}:k,l\in\mathbb{Z} \right\}$ for all $j \in S$, for any $m \ge \max\{\ell_j : j \in S\}$ (so $m\ge j$ for every $j\in S$), $M_1 M_2 \dots M_m \mathbb{Z}^2$ is contained in the period lattice of $\hat{\delta}_{{M_1}^{-1} \cdots {M_j}^{-1} D_j}$, hence, we have  $\hat{\delta}_{{M_1}^{-1} \cdots {M_j}^{-1} D_j}(x+\lambda + b_\lambda)=\hat{\delta}_{{M_1}^{-1} \cdots {M_j}^{-1} D_j}(x+\lambda)$ for all $x \in \mathbb{R}^2$. Before summing over the shifted set, note that these shifted frequencies are distinct. Indeed, if $\lambda+b_\lambda=\lambda'+b_{\lambda'}$ with $\lambda\ne\lambda'$, then $\lambda-\lambda'\in M_1\cdots M_m\mathbb Z^2$. Periodicity would make the Fourier transform of the finite convolution equal to $1$ at $\lambda-\lambda'$, contradicting orthogonality of its spectrum $\Lambda$. Hence the shift map is injective, and we obtain $$\sum_{\gamma \in \{\lambda + b_\lambda : \lambda \in \Lambda\}} \left| \prod_{j \in S} \hat{\delta}_{{M_1}^{-1} \cdots {M_j}^{-1} D_j}(x + \gamma) \right|^2 = \sum_{\lambda \in \Lambda} \left| \prod_{j \in S} \hat{\delta}_{{M_1}^{-1} \cdots {M_j}^{-1} D_j}(x + \lambda) \right|^2, \quad \forall x \in \mathbb{R}^2.$$
By using Lemma~\ref{original:Q} we can get the first conclusion in(iii).\\
If $0\in\Lambda$, its shifted value is $0$ because $b_0=0$, and the asserted inclusion holds for this point. For any nonzero $\lambda\in\Lambda$, it can be written as $\lambda = \sum_{j \in S} c_j$ with 
$c_j \in (\{0\} \cup U_j \cup -U_j )$. Let $S = \{n_1, n_2, \cdots, n_s\}$ with $k_{n_1} < k_{n_2} < \cdots < k_{n_s}$ as in (ii) and define $t = \min\{i : c_{n_i} \neq 0\}$. Then, By the residue argument in (i) and the fact that $U_j=-U_j$, we have $U_{n_t} + \sum_{t < i \le s} (\{0\} \cup U_{n_i}) = U_{n_t}$. so we have $\lambda \in U_{n_t}$. Since $m \geq \max\{\ell_j : j \in S\}$, From the Lemma~\ref{lem:U-properties} (iii) shows that $U_j + b_{\lambda} ={U_j}$ for all $j \in S$, so $U_{n_t} + b_{\lambda} =U_{n_t}$ which implies $\lambda + b_{\lambda} \in U_{n_t}$. Hence, we have $\{\lambda + b_{\lambda} : \lambda \in \Lambda \} \subset \sum_{j \in S} (\{0\} \cup U_j \cup -U_j)$  for any  $b_{\lambda} \in M_1 M_2 \dots M_m \mathbb{Z}^2$ with $b_0 = 0$.
The second conclusion in (iii) is proven. 
\end{proof}

\begin{shareddefi}[{\cite[Definition~3.1]{AFL2019}}]\label{def:equi-positive}
Following the one-dimensional definition of An, Fu and Lai \cite[Definition~3.1]{AFL2019} (see also \cite[Definition~4.4(i)]{DL1}), we use its higher-dimensional formulation below.\par
  Let \(\Phi\) be a collection of probability measures on a compact set \(T \subset \mathbb{R}^s\).  
We say that \(\Phi\) is an equi-positive family if there exists \(\epsilon_0 > 0\) such that for all \(x \in [0, 1]^s\) and \(\nu \in \Phi\), there exists \(k_{x,\nu} \in \mathbb{Z}^s\) such that  
\[|\hat{\nu}(x + k_{x,\nu})| \geq \epsilon_0.\]  
\end{shareddefi}
\begin{shareddefi}[{\cite[Definition~3.3]{AFL2019}}]\label{def:admissible}
Following An, Fu and Lai \cite[Definition~3.3]{AFL2019} (see also \cite[Definition~4.4(ii)]{DL1}), we use the following formulation in $\mathbb R^s$.\par
 For any Borel probability measure \(\mu\) on \(\mathbb{R}^s\), the integral periodic zero set is defined to be the set

\[\mathcal{Z}(\mu) = \{\xi \in \mathbb{R}^s : \hat{\mu}(\xi + k) = 0, \text{ for all } k \in \mathbb{Z}^s\}.\]

We say that a family of measures \(\Phi \subset \mathcal{P}(T)\) is an admissible family if for all \(\nu \in \Phi\), \(\mathcal{Z}(\nu) = \emptyset\) and for any possible weak limits of \(\Phi\), their integral periodic zero sets are also empty sets. We say that a sequence of measures \(\{\nu_n\}\) is an admissible sequence if \(\{\nu_n\}\) converges weakly and it forms an admissible family.
\end{shareddefi}
\begin{shareddefi}[{\cite[Section~2.2]{AFL2019}}]\label{def:equi-continuous}
See An, Fu and Lai \cite[Section~2.2]{AFL2019}; see also \cite[Definition~4.4(iii)]{DL1}.\par
    We say a family of functions \(\Psi\) defined on \(\mathbb{R}^2\) is equi-continuous, if for \(\varepsilon > 0\), there is a number \(\delta > 0\) such that \(|f(x) - f(y)| \leq \varepsilon\) holds for all \(f \in \Psi\) and all \(x, y \in \mathbb{R}^2\) with \(\|x - y\| < \delta\).
\end{shareddefi}

\begin{lem}[{\cite[Corollary~3.4]{LW2024}}]\label{lem:boundary-support}
This is Corollary~3.4 of Li and Wang \cite[Corollary~3.4]{LW2024}.\par
Let $\mu \in \mathcal{P}(\mathbb{R}^d)$ with $\mathrm{spt}(\mu) \subseteq [0, 1]^d$. If $\mathcal{Z}(\mu) \neq \emptyset$, then we have
\begin{equation}\label{eq:suff-7}
\mathrm{spt}(\mu) \subseteq [0, 1]^d \setminus (0, 1)^d.
\end{equation}
\end{lem}

\begin{lem}\label{lem:tail-positive}
Let $\mu$ be defined by \eqref{1.1} under the standing assumptions \eqref{pre:assumptions}.Let $\Phi = \{\mu_{>k} := \delta_{M_{k+1}^{-1} D_{k+1}} * \delta_{M_{k+1}^{-1}M_{k+2}^{-1} D_{k+2}} * \cdots * \delta_{M_{k+1}^{-1} \cdots M_{k+n}^{-1} D_{k+n}} * \cdots : k = 0, 1, 2, \dots\}$.
Then there exist two constants $\epsilon_0 > 0 $ and $\theta_0 > 0$ such that for all  $x \in [0, 1]^2$  and all $\mu_{>k} \in \Phi$, there exists an integer vector $k_{x, \nu} \in \mathbb{Z}^2$ with $\nu=\mu_{>k}$ such that
\begin{equation}\label{eq:suff-8}
 |\hat{\mu}_{>k}(y + x + k_{x, \nu})| > \frac{1}{2} \epsilon_0, \quad \forall y \in [-\theta_0, \theta_0]^2. 
\end{equation}
\end{lem}
\begin{proof}
Since $p_n>a_n>0$ and $q_n>b_n>0$ are integers, $a_n\le p_n-1$, $b_n\le q_n-1$, and $p_n,q_n\ge2$. Hence
\[
\sum_{r=1}^{\infty}\frac{a_{k+r}}{p_{k+1}\cdots p_{k+r}}
\le\sum_{r=1}^{\infty}\frac{p_{k+r}-1}{p_{k+1}\cdots p_{k+r}}=1,
\]
and the same estimate holds with $a,p$ replaced by $b,q$. Thus $\operatorname{spt}(\mu_{>k})\subseteq[0,1]^2$, and $\Phi$ is a family of probability measures on $[0,1]^2$.

Take the number sequence below: $$d_{k+1} = (a_{k+1}, 0)^{\mathrm{T}} \in D_{k+1},\quad d_{k+2} = (0, b_{k+2})^{\mathrm{T}} \in D_{k+2},\quad
d_n = (0, 0)^{\mathrm{T}} \quad n \geq k+3.$$
 We take the point $x_k = \left( \frac{a_{k+1}}{p_{k+1}}, \frac{b_{k+2}}{q_{k+1}q_{k+2}} \right)$, assume $M = \sup_n p_n < \infty$ and $N =  \sup_n q_n < \infty$, we can get $$
\frac{1}{M} \leq \frac{a_{k+1}}{p_{k+1}} \leq \frac{p_{k+1}-1}{p_{k+1}} \leq 1 - \frac{1}{M},\quad
\frac{1}{N^2} \leq \frac{b_{k+2}}{q_{k+1}q_{k+2}} \leq \frac{q_{k+2}}{q_{k+1}q_{k+2}} \leq \frac{1}{2}.$$
Let $$\mathcal{K}= \left[ \frac{1}{M}, 1 - \frac{1}{M} \right] \times \left[ \frac{1}{N^2}, \frac{1}{2} \right] \subset (0,1)^2,$$ $\mathcal{K}$ is a compact set, we can get $x_k\in\mathcal K\cap\operatorname{spt}(\mu_{>k})$ for every $k\ge0$, with $\mathcal K\subset(0,1)^2$, which implies the support of $\mu_{>k}$ meets $(0,1)^2$, so we have $\mathrm{spt}(\mu_{>k}) \nsubseteq [0, 1]^2\setminus (0, 1)^2$. From Lemma~\ref{lem:boundary-support},we can conclude that $\mathcal{Z}(\mu_{>k}) = \emptyset$.
We next verify the same property for every weak limit; convergence of support points alone is not sufficient. Choose an integer $L\ge2$ such that
$2^{-L}<\min\{1/(2M),1/4\}$, and set
\[
\mathcal K'=\left[\frac1M,1-\frac1M+2^{-L}\right]
\times\left[\frac1{N^2},\frac12+2^{-L}\right]\subset(0,1)^2.
\]
In the independent-digit representation of $\mu_{>k}$, fix the first two digits as above and the next $L-2$ digits to be zero. This event has probability $3^{-L}$. The remaining tail has each coordinate between $0$ and $2^{-L}$, by the preceding telescoping estimate and $p_n,q_n\ge2$. Thus
\[
\mu_{>k}(\mathcal K')\ge3^{-L}\qquad(k\ge0).
\]
If $\mu_{>k_j}$ converges weakly to $\nu_0$, the closed-set inequality for weak convergence gives
\[
\nu_0(\mathcal K')\ge\limsup_{j\to\infty}\mu_{>k_j}(\mathcal K')\ge3^{-L}>0.
\]
Consequently, $\operatorname{spt}(\nu_0)\cap(0,1)^2\ne\varnothing$, and Lemma~\ref{lem:boundary-support} gives $\mathcal Z(\nu_0)=\varnothing$. By Definition~\ref{def:admissible}, $\Phi$ is an admissible family.

We now prove uniform equi-positivity. Let $\overline\Phi$ be the weak closure of $\Phi$ in $\mathcal P([0,1]^2)$. This closure is compact, and the preceding argument shows $\mathcal Z(\nu)=\varnothing$ for every $\nu\in\overline\Phi$. For each $(x,\nu)\in[0,1]^2\times\overline\Phi$, choose $h\in\mathbb Z^2$ with $|\widehat\nu(x+h)|>0$. For fixed $h$, the map
\[
(x,\nu)\longmapsto |\widehat\nu(x+h)|
\]
is jointly continuous: weak convergence gives continuity in $\nu$ at a fixed frequency, and the common support $[0,1]^2$ gives the uniform estimate
\[
|\widehat\nu(u)-\widehat\nu(v)|\le2\pi\sqrt2\,\|u-v\|.
\]
Each chosen nonzero value therefore remains larger than half its value in a neighborhood of $(x,\nu)$. A finite subcover of the compact product $[0,1]^2\times\overline\Phi$ yields a constant $\epsilon_0>0$ such that, for every $x\in[0,1]^2$ and $\nu\in\Phi$, there is $k_{x,\nu}\in\mathbb Z^2$ satisfying
\[
|\widehat\nu(x+k_{x,\nu})|>\epsilon_0.
\]
This is the uniform equi-positivity required in Definition~\ref{def:equi-positive}.

Moreover, since $\Phi$ consists of probability measures on $[0,1]^2$, its Fourier transforms are equi-continuous, as the displayed estimate shows. Take $\theta_0=\epsilon_0/(8\pi)$. For every $y\in[-\theta_0,\theta_0]^2$ and the same choice of $k_{x,\nu}$,
\[
|\widehat\nu(y+x+k_{x,\nu})|
\ge |\widehat\nu(x+k_{x,\nu})|-2\pi\sqrt2\,\|y\|
>\epsilon_0-4\pi\theta_0=\frac12\epsilon_0.
\]
Thus \eqref{eq:suff-8} holds with constants independent of $x$ and $k$. The proof is completed.
\end{proof}

\paragraph{Two observations for the recursive construction.}
First, Lemma~\ref{lem:tail-positive} applies at any $x\in\mathbb R^2$: write $x=x'+z$ with $x'\in[0,1)^2$, $z\in\mathbb Z^2$, and replace the chosen integer vector by $k_{x',\nu}-z$. By decreasing $\epsilon_0$ and $\theta_0$ if necessary, we may assume $\epsilon_0\le1/2$, $\theta_0\le1/(16\pi)$ and choose $k_{0,\nu}=0$, since $|\widehat\nu(y)|\ge1-4\pi\theta_0$ for $y\in[-\theta_0,\theta_0]^2$.

Second, the construction preserves the stronger difference property
\begin{equation}\label{eq:suff-difference-invariant}
0\in\Lambda_k,\qquad
(\Lambda_k-\Lambda_k)\setminus\{0\}\subseteq\bigcup_{i=1}^{n_k}U_i.
\end{equation}
To see how this property permits induction, suppose it holds for a spectrum $\Lambda_k$ of $\mu_{n_k}$, and choose $c_i\in U_i$ for $n_k<i\le n_{k+1}$. For two different choices in
$\Lambda_k+\sum_{i=n_k+1}^{n_{k+1}}\{0,c_i,-c_i\}$, the old-frequency difference is either zero or belongs to one $U_j$ with $j\le n_k$; every nonzero new-coordinate difference belongs to its own $U_i$. These indices are distinct. The least-order residue argument of Lemma~\ref{lem:finite-spectra}(i) therefore puts their sum in one $U_i$ with $i\le n_{k+1}$. In particular the sum is nonzero and is a Fourier zero of $\mu_{n_{k+1}}$. There are $3^{n_{k+1}}$ such frequencies, so the dimension argument in Lemma~\ref{lem:finite-spectra}(ii) proves that they form a spectrum and satisfy \eqref{eq:suff-difference-invariant}. Finally, individual shifts in $R_m\mathbb Z^2$, with $m\ge\max_{i\le n_{k+1}}\ell_i$, preserve each $U_i$ by Lemma~\ref{lem:U-properties}(iii). They consequently preserve the difference property as well as spectrality by Lemma~\ref{lem:finite-spectra}(iii). This justifies every later induction step, including those after the first shifts.

\textbf{Proof of the sufficiency.}

\par\medskip\noindent\textbf{Case A.}
Assume that $\mathcal{I}_0 = \{n : \ell_n = n, n > 0, \ell_i \leq n \text{ for every } i \leq n\}$ is infinite.

We use the equi-positivity construction of \cite[Theorem~3.2]{AFL2019}, with the difference property above providing the required finite spectra.

For $n\geq 1$, we take  $$c_n = \begin{pmatrix}
3^{k_n} \theta(p_1 \dots p_{\ell_n}) & 0 \\
0 & 3^{\tilde{k}_n} \theta(q_1 \dots q_{\ell_n})
\end{pmatrix} 
\begin{pmatrix}
\delta_{1n} \\
\delta_{2n}
\end{pmatrix} \in U_n.$$ Let

$\mu_{>k} := \delta_{M_{k+1}^{-1} D_{k+1}} * \delta_{M_{k+1}^{-1}M_{k+2}^{-1} D_{k+2}} * \cdots * \delta_{M_{k+1}^{-1} \cdots M_{n}^{-1} D_{n}} * \cdots, \quad k = 1, 2, \dots$.

We first choose \( n_1 \in \mathcal{I}_0 \) and define
$$\Lambda_1 = \{\mathbf{0}, c_1,-c_1\} + \{\mathbf{0}, c_2,-c_2\} + \cdots + \{\mathbf{0}, c_{n_1},-c_{n_1}\}.$$

Since \(\mathcal{I}_0\) is infinite and \( p_n,q_n \geq 2 \), we can find \( n_2 \in \mathcal{I}_0 \) with $n_2>n_1$ such that
$$(M_1 M_2 \cdots M_{n_2})^{-1} \Lambda_1 \subset \left[ -\frac{\theta_0}{2^2}, \frac{\theta_0}{2^2} \right]^2.$$

Let
$$\Lambda_{1,2} = \{\mathbf{0}, c_{n_1+1},-c_{n_1+1}\} + \{\mathbf{0}, c_{n_1+2},-c_{n_1+2}\} + \cdots + \{\mathbf{0}, c_{n_2},-c_{n_2}\}.$$

Then, Lemma~\ref{lem:tail-positive}, applied at $R_{n_2}^{-1}\lambda$ and using the preceding observations, shows that for each $\lambda\in\Lambda_{1,2}$ there exists an integer vector \( k_{1,\lambda} \in \mathbb{Z}^2\) with \( k_{1,0} = \mathbf{0} \) such that the following inequality holds simultaneously for all $\gamma\in\Lambda_1$:
$$
\left| \widehat\mu_{>n_2} \left(\left({M_1 M_2 \cdots M_{n_2}} \right)^{-1}(\gamma + \lambda) + k_{1,\lambda}\right)  \right| > \frac{1}{2} \epsilon_0.$$
By Lemma~\ref{lem:finite-spectra} (ii), we get that \( \Lambda_1 + \Lambda_{1,2} \subset \sum_{j=1}^{n_2} (\{\mathbf{0}\} \cup U_j\cup -U_j) \) is a spectrum of  
\( \delta_{M_1^{-1}D_1} * \cdots * \delta_{M_1^{-1}M_2^{-1}\dots M_{n_2}^{-1}D_{n_2}} \). Since \( n_2 \in \mathcal{I}_0 \), Lemma~\ref{lem:U-properties} (iii) and Lemma~\ref{lem:finite-spectra} (iii)  
show that  $$\Lambda_2 := \{ \gamma + \lambda + M_1 M_2 \cdots M_{n_2} k_{1,\lambda} : \gamma \in \Lambda_1, \lambda \in \Lambda_{1,2} \}.$$
is also a spectrum of the probability measure $\delta_{M_1^{-1}D_1} * \cdots * \delta_{M_1^{-1}M_2^{-1}\cdots M_{n_2}^{-1}D_{n_2}}$ and  
$$ \Lambda_2 \subset \sum_{j=1}^{n_2} (\{\mathbf{0}\} \cup U_j \cup -U_j). $$ 
It is clear that \( \Lambda_1 \subset \Lambda_2 \) (by using \( k_{1,0} = \mathbf{0} \)) and  
\begin{equation}\label{eq:suff-9}
 \left| \hat{\mu}_{>n_2} \left(\left( M_1 M_2 \cdots M_{n_2}\right)^{-1} \lambda \right) \right| > \frac{1}{2} \epsilon_0, \quad \forall \lambda \in \Lambda_2.    
\end{equation}
Continuing in this way, preserving \eqref{eq:suff-difference-invariant} by the preceding observations, we can find a strictly increasing sequence $\{n_k\}_{k=1}^\infty \subset \mathcal{I}_0$ and  
$\Lambda_k$ such that properties \eqref{eq:suff-10}, \eqref{eq:suff-11}, \eqref{eq:suff-12} and the following claim hold.  
\begin{equation}\label{eq:suff-10}
\mathbf{0} \in \Lambda_k \subset \Lambda_{k+1}, \quad k = 1, 2, \ldots, 
\end{equation}
\begin{equation}\label{eq:suff-11}
(M_1 M_2 \cdots M_{n_{k+1}})^{-1} \Lambda_k \subset \left[ -\frac{\theta_0}{2^{k+1}}, \frac{\theta_0}{2^{k+1}} \right]^2, \quad k = 1, 2, \ldots,  
\end{equation}
\begin{equation}\label{eq:suff-12}
\left| \hat{\mu}_{>n_k} \left(\left( M_1 M_2 \cdots M_{n_k}\right)^{-1} \lambda \right) \right| > \frac{1}{2} \epsilon_0, \quad  \quad \forall \lambda \in \Lambda_k, \quad k = 2, 3, \ldots   
\end{equation}
\textbf{Claim.} The set $\Lambda_k$ is a spectrum of the probability measure $\delta_{M_1^{-1}D_1} * \delta_{M_1^{-1}M_2^{-1}D_2} * \cdots * \delta_{M_1^{-1}M_2^{-1}\dots M_{n_k}^{-1}D_{n_k}}$ for $k = 1, 2, \dots$

Let \(\Lambda = \bigcup_{k=1}^\infty \Lambda_k\). We shall prove \(\Lambda\) is a spectrum of \(\mu\).

For any \(a \neq b \in \Lambda\), \eqref{eq:suff-10} shows that \(a \neq b \in \Lambda_k\) for some \(k > 0\). Hence, \(a - b\) is a zero point of the Fourier transform of \(\delta_{M_1^{-1}D_1} * \delta_{M_1^{-1}M_2^{-1}D_2} * \cdots * \delta_{M_1^{-1}M_2^{-1}\dots M_{n_k}^{-1}D_{n_k}}\).  
Hence, \(\hat{\mu}(a - b) = 0\), which implies \(E_\Lambda\) is an orthogonal family of \(L^2(\mu)\).

Assume, on the contrary, that $\Lambda$ is not a spectrum of \(\mu\). Then, Lemma~\ref{original:Q} shows that $Q_{\mu,\Lambda}(x_0) < 1$ for some $x_0 \in \mathbb{R}^2$. Recall that $\hat{\Phi} := \{\hat{\mu}_{>k} : \mu_{>k} \in \Phi\}$ is equi-continuous. From \eqref{eq:suff-11}, it follows that

\begin{equation}\label{eq:suff-13}
\beta_k := \inf_{\lambda \in \Lambda_k} \left| \hat{\mu}_{> n_{k+1}} ((M_1 M_2 \cdots M_{n_{k+1}})^{-1}(\lambda + x_0)) \right| \to 1 \text{ as } k \to \infty.   
\end{equation}

In virtue of \eqref{eq:suff-12}, equi-continuity and $R_{n_k}^{-1}x_0\to0$, there exists $k_0\ge2$, chosen large enough that $\beta_k>0$ for $k\ge k_0$, such that we have
\begin{equation}\label{eq:suff-14}
\left| \hat{\mu}_{> n_k} ((M_1 M_2 \cdots M_{n_k})^{-1}(\lambda + x_0)) \right| \geq \frac{1}{4} \epsilon_0, \quad \lambda \in \Lambda_k, \quad k \geq k_0    
\end{equation}

Let

\[
Q_k(x_0) = \sum_{\lambda \in \Lambda_k} |\hat{\mu}(\lambda + x_0)|^2, \quad k = 1, 2, \dots.
\]

Then, \eqref{2.1} and \eqref{eq:suff-14} show
\begin{equation}\label{eq:suff-15}
\begin{aligned}
Q_{k+1}(x_0) - Q_k(x_0) 
&= \sum_{\lambda \in \Lambda_{k+1} \setminus \Lambda_k} \left| \prod_{n=1}^{\infty} m_{D_n}((M_1 \cdots M_n)^{-1}(\lambda + x_0)) \right|^2 \\
&\ge \frac{1}{16} \epsilon_0^2 \sum_{\lambda \in \Lambda_{k+1} \setminus \Lambda_k} \left| \prod_{n=1}^{n_{k+1}} m_{D_n}((M_1 \cdots M_n)^{-1}(\lambda + x_0)) \right|^2, \quad k \ge k_0.
\end{aligned}
\end{equation}
The preceding claim shows
$$\sum_{\lambda \in \Lambda_{k+1}} \left| \prod_{n=1}^{n_{k+1}} m_{D_n}(M_1^{-1} \cdots M_n^{-1}(\lambda + x_0)) \right|^2 = 1, \quad k = 1, 2, \ldots$$

For $\lambda\in\Lambda_k$, the convolution identity at $n_{k+1}$ gives
\[
Q_k(x_0)\ge\beta_k^2\sum_{\lambda\in\Lambda_k}|\widehat\mu_{n_{k+1}}(\lambda+x_0)|^2.
\]
Hence, the definition of \(\beta_k\) in \eqref{eq:suff-13} and inequality \eqref{eq:suff-15} imply

$$Q_{k+1}(x_0) - Q_k(x_0) \geq \frac{1}{16} {\epsilon_0}^2[1 - ({\beta_k}^2)^{-1} Q_k(x_0)], \quad k \ge k_0.
$$

Therefore, the limit property in \eqref{eq:suff-13} shows

\[
\begin{split}
\liminf_{k \to \infty} (Q_{k+1}(x_0) - Q_k(x_0)) 
& \geq \frac{1}{16} \epsilon_0^2 \left( 1 - \lim_{k \to \infty} (\beta_k^2)^{-1} \lim_{k \to \infty} Q_k(x_0) \right) \\
& = \frac{1}{16} \epsilon_0^2 \left( 1 - Q_{\mu, \Lambda}(x_0) \right) > 0.
\end{split}
\]

Together with \eqref{eq:suff-10}, the above inequalities imply

\begin{align*}
1 > Q_{\mu, \Lambda}(x_0) &= Q_{k_0}(x_0) + \sum_{k=k_0}^{\infty} [Q_{k+1}(x_0) - Q_k(x_0)] \\
&\geq \sum_{k=k_0}^{\infty} [Q_{k+1}(x_0) - Q_k(x_0)] = +\infty.
\end{align*}

This is impossible. Therefore, $\Lambda$ is a spectrum of $\mu$. This proves the converse of Theorem~\ref{thm1} in Case A.

Before proving Case B, we establish three auxiliary lemmas. They adapt
\cite[Lemmas~2.4--2.6]{CDLW2024} to the present planar, three-digit setting;
the coordinate estimates and sign choices needed here are proved below.
\begin{lem}\label{lem:block-growth}\cite[cf. Lemma~2.4]{CDLW2024}
 Assume that $k_i\neq k_j$, $\tilde{k}_i\neq\tilde{k}_j$ for $i>j>0$, that $(k_i-k_j)(\tilde{k}_i-\tilde{k}_j)>0$ for $i\ne j$, and that the normalization in Section~\ref{sect.3} holds. Furthermore, assume that there exists a positive integer $n_0$ such that for any $n \geq n_0$ there exists an integer $j_n < \ell_n$ satisfying $\ell_{j_n} > \ell_n$

\begin{itemize}
    \item[(i)] For any $i \geq n_0$, there is at least one member of the group $p_i, \, p_{i+1}, \, \cdots, \, p_{i+c}$ which belongs to $\mathbb{Z} \backslash 3\mathbb{Z}$ larger than or equal to $2$.
    
    \item[(ii)] \textit{There exists a positive integer $N_1 \geq 1$ such that}
    \begin{equation}\label{eq:suff-16}
        \frac{a_n}{\theta(p_{\ell_i+1} \cdots p_n)} \leq 1, \quad n_0 \leq i \leq \ell_i \leq n -N_1. 
    \end{equation}
    
    \item[(iii)] \textit{For any $n \geq n_0 + c$, we have $v_3(p_n) < \max\{v_3(a_j) : \, j > 0\}$.}
\end{itemize}
The analogous statements hold with $p_i,a_i$ replaced by $q_i,b_i$. The same $N_1$ may be used for both coordinates.
\end{lem}

\begin{proof}
(i)Given $i \geq n_0$, suppose $p_i, \, p_{i+1}, \, \dots, \, p_{i+c}$ all belong to $3\mathbb{Z}$. From the assumption $\gcd(p_n, a_n) = 1$, it is clear that $a_i, \, a_{i+1}, \, \dots, \, a_{i+c}$ all belong to $\mathbb{Z} \backslash 3\mathbb{Z}$. Hence, $k_i < k_{i+1} < \dots < k_{i+c}$, which implies $\ell_i = i$ since  $i \leq \ell_i \leq i + c$. On the other hand, however, our assumption shows for the integer $i$, there is a positive integer $j < \ell_i$ such that $\ell_j > \ell_i$. Then, we have $k_j > k_{\ell_j} > k_i$. In virtue of $\ell_i = i$, we have $j < i$. Since $p_i\in 3\mathbb{Z}$  and $a_i \in \mathbb{Z} \backslash 3\mathbb{Z}$ , we have
$$
k_i = v_3(p_1 p_2 \cdots p_i) - 1 > v_3(p_1 p_2 \cdots p_j) - 1 \geq k_j,$$
which leads to a contradiction. Therefore, at least one member of $p_i, \, p_{i+1}, \, \dots, \, p_{i+c}$ belongs to $\mathbb{Z} \backslash 3\mathbb{Z}$, which is larger than or equal to $2$. The conclusion (i) is proven.

(ii) Choose an integer $s\ge1$ with $2^s>\max\{\sup_n a_n,\sup_n b_n\}$ and take $N_1=s(c+1)$. Partition the first $N_1$ factors after $\ell_i$ into $s$ consecutive blocks of length $c+1$. By (i), each block contains a factor not divisible by $3$, and that factor is at least $2$. Thus, whenever $n\ge\ell_i+N_1$ and $i\ge n_0$,
\[
\theta(p_{\ell_i+1}\cdots p_n)\ge2^s>\sup_r a_r\ge a_n.
\]
This proves \eqref{eq:suff-16}; we retain the stronger bound $\theta(p_{\ell_i+1}\cdots p_n)>\sup_r a_r$ for later use.

(iii)Suppose $v_3(p_n) \ge \max\{v_3(a_j) : j > 0\}$ for some $n \ge n_0 + c$. For any $j$ and $m$ with $j < n \le m$, we have $k_m = v_3(p_1p_2\cdots p_m) - 1 - v_3(a_m) \ge v_3(p_1p_2\cdots p_j) + v_3(p_n) - 1 - v_3(a_m) \ge v_3(p_1p_2\cdots p_j) - 1 \ge k_j$. In fact, by the assumption that $k_m \neq k_j$, we have $k_m > k_j$. Let $k_s = \max\{k_j : n_0 \le j \le n - 1\}$. According to the definition of $\ell_s$, we have $\ell_s = n - 1$.

On the other hand, however, for the integer $s$, there exists a positive integer $j_0$ with $j_0 < \ell_s$ such that $\ell_{j_0} > \ell_s$, which implies $\ell_{j_0} \ge n$. Noting that $j_0 < n$, according to the above argument, we get $k_{\ell_{j_0}} > k_{j_0}$, which is a contradiction to the definition of $\ell_{j_0}$. The statement (iii) is proven.

\end{proof}

\begin{lem}\label{lem:block-lower-bound}\cite[cf. Lemma~2.5]{CDLW2024}
    Assume that $k_i\neq k_j$, $\tilde{k}_i \neq\tilde{k}_j $ for any $i>j>0$, $(k_i-k_j) \times (\tilde{k}_i-\tilde{k}_j)>0$ for all $i\ne j$, and the normalization in Section~\ref{sect.3} holds. Furthermore, assume that there exists a positive integer $n_0$ such that for any $n \geq n_0$ there exists an integer $j_n < \ell_n$ satisfying $\ell_{j_n} > \ell_n$. Then, there are small constants $\varepsilon > 0$ and $\theta_0 > 0$ such that for any $n_1,n_2\in\mathcal I$ with $n_1\ge n_0+c$ and $n_2>n_1+N_1$, there exists a spectrum $\Lambda = \sum_{i=n_1+1}^{n_2}\{\mathbf{0}, \, c_i, -c_i\}$ of $*_{i=n_1+1}^{n_2} \delta_{M_1^{-1} M_2^{-1} \cdots M_i^{-1} D_i}$ such that
\begin{equation}\label{eq:suff-17}
\inf_{\lambda \in \Lambda, \, \|y\| \le \theta_0} \left\{ \prod_{j=1}^{c} \left| m_{M_{n_2+1}^{-1} \cdots M_{n_2+j}^{-1} D_{n_2+j}} \left((M_1 M_2 \cdots M_{n_2})^{-1}\lambda + y \right) \right| \right\} > \varepsilon.
\end{equation}
\end{lem}

\begin{proof}
We retain the two-part construction. Write $D=\max_n \{a_n\}$ and $\mathcal S=\{n_1+1,\ldots,n_2\}$, and put
\[
\mathcal S_1=\left\{i\in\mathcal S:
\frac{D\theta(p_1\cdots p_{\ell_i})}{\theta(p_1\cdots p_{n_2+1})}\ge1\right\},
\qquad \mathcal S_2=\mathcal S\setminus\mathcal S_1.
\]
For $i\in\mathcal S_1$, choose $\tau_i\in\{-1,1\}$ so that
$\tau_i\theta(p_{\ell_i+1}\cdots p_{n_2+c})\equiv\delta_{1i}\pmod3$.
This is possible since the factor multiplying $\tau_i$ is coprime to $3$; its indices are valid because $\ell_i\le i+c\le n_2+c$.
Take $c_i=(c_i^{(1)},c_i^{(2)})^{\mathrm{T}}$, where
\begin{equation}\label{eq:suff-18}
c_i^{(1)}=\begin{cases}
\tau_i3^{k_i}\theta(p_1\cdots p_{n_2+c}),&i\in\mathcal S_1,\\
3^{k_i}\theta(p_1\cdots p_{\ell_i})\delta_{1i},&i\in\mathcal S_2,
\end{cases}
\qquad
c_i^{(2)}=3^{\tilde k_i}\theta(q_1\cdots q_{\ell_i})\delta_{2i}.
\end{equation}
After division by their respective defining scales, the two coordinates have residues $\delta_{1i}$ and $\delta_{2i}$ with the same positive branch of \eqref{4.3}. Hence $c_i\in U_i$. Lemma~\ref{lem:finite-spectra}(ii) shows that
$\Lambda=\sum_{i=n_1+1}^{n_2}\{0,c_i,-c_i\}$ is the required finite spectrum.
Write $\lambda=\sum_{i\in\mathcal S}t_i$ with $t_i=e_i c_i$, $e_i\in\{0,1,-1\}$.

For $1\le j\le c$ and $i\in\mathcal S_1$, the first-coordinate identity is
\begin{equation}\label{eq:suff-19}
\frac{a_{n_2+j}c_i^{(1)}}{p_1\cdots p_{n_2+j}}
=\tau_i3^{k_i-k_{n_2+j}-1}\theta(a_{n_2+j})
\theta(p_{n_2+j+1}\cdots p_{n_2+c}).
\end{equation}
If there is a nonzero $t_i$ in $\mathcal S_1$, let $k_{i_1}$ be the least $k_i$ among such indices. The unique least power of $3$ cannot cancel, so
\begin{equation}\label{eq:suff-20}
\sum_{i\in\mathcal S_1}\frac{a_{n_2+j}t_i^{(1)}}{p_1\cdots p_{n_2+j}}
\in3^{k_{i_1}-k_{n_2+j}-1}(\mathbb Z\setminus3\mathbb Z).
\end{equation}
If there is no such index, the sum is zero.

For $i\in\mathcal S_2$, necessarily $\ell_i\le n_2$: otherwise $\theta(p_1\cdots p_{\ell_i})/\theta(p_1\cdots p_{n_2+1})$ would be an integer at least $1$, contrary to the definition of $\mathcal S_2$. Thus
\begin{equation}\label{eq:suff-21}
\frac{a_{n_2+j}c_i^{(1)}}{p_1\cdots p_{n_2+j}}
=\frac{3^{k_i-k_{n_2+j}-1}\theta(a_{n_2+j})\delta_{1i}}
{\theta(p_{\ell_i+1}\cdots p_{n_2+j})}.
\end{equation}
Moreover, $\theta(p_{\ell_i+1}\cdots p_{n_2+1})>D$, so the ratio of the $\theta$ factors in \eqref{eq:suff-21} is at most $D/(D+1)$. If there is a nonzero $t_i$ in $\mathcal S_2$, let $k_{i_2}$ be the largest $k_i$ among such indices. Distinctness of the integer orders gives
\begin{equation}\label{eq:suff-22}
\left|\sum_{i\in\mathcal S_2}\frac{a_{n_2+j}t_i^{(1)}}{p_1\cdots p_{n_2+j}}\right|
<\frac{D}{D+1}\sum_{r=0}^{\infty}3^{k_{i_2}-k_{n_2+j}-1-r}
=\frac{D}{2(D+1)}3^{k_{i_2}-k_{n_2+j}}.
\end{equation}
If this set is empty, the sum is zero and the following estimates use this value directly.

Let $\mathcal D_n=\operatorname{diag}(a_n,b_n)$ and $D_0=\{(0,0)^{\mathrm{T}},(1,0)^{\mathrm{T}},(0,1)^{\mathrm{T}}\}$. With $\alpha_j=a_{n_2+j}\lambda^{(1)}/(p_1\cdots p_{n_2+j})$ and $\beta_j=b_{n_2+j}\lambda^{(2)}/(q_1\cdots q_{n_2+j})$, we have
\begin{equation}\label{eq:suff-23}
m_{M_{n_2+1}^{-1}\cdots M_{n_2+j}^{-1}D_{n_2+j}}(R_{n_2}^{-1}\lambda)
=m_{D_0}(\mathcal D_{n_2+j}R_{n_2+j}^{-1}\lambda)
=\frac{1+e^{2\pi i\alpha_j}+e^{2\pi i\beta_j}}3.
\end{equation}
Its zeros modulo $\mathbb Z^2$ are $(1/3,2/3)$ and $(2/3,1/3)$. It therefore suffices to keep the first coordinate uniformly away from both corresponding residue classes. Write
\[
\|r\|_{1/3}:=\operatorname{dist}\bigl(r,(\mathbb Z+1/3)\cup(\mathbb Z+2/3)\bigr).
\]

\par\medskip\noindent\textbf{Case I.}\quad
$\{i\in\mathcal S_1:t_i\ne\mathbf{0}\}=\varnothing$ or $k_{i_1}>k_{n_2+j}$.
\par\nobreak\smallskip
\noindent By \eqref{eq:suff-20}, the $\mathcal S_1$ sum is an integer. For a nonzero $\mathcal S_2$ sum, $\ell_{i_2}\le n_2$ implies $k_{i_2}<k_{n_2+j}$. Consequently, \eqref{eq:suff-22} gives
\begin{equation}\label{eq:suff-24}
\operatorname{dist}(\alpha_j,\mathbb Z)<\frac{D}{6(D+1)},
\qquad \|\alpha_j\|_{1/3}>\frac16.
\end{equation}
The same conclusion holds when the $\mathcal S_2$ sum is zero.

\par\medskip\noindent\textbf{Case II.}\quad
$\{i\in\mathcal S_1:t_i\ne\mathbf{0}\}\ne\varnothing$ and $k_{i_1}<k_{n_2+j}$.
\par\nobreak\smallskip
\noindent Every index in $\mathcal S_1$ has larger $k$-value than every index in $\mathcal S_2$. Indeed, the threshold defining the two sets gives
$\theta(p_1\cdots p_{\ell_u})>\theta(p_1\cdots p_{\ell_v})$ for $u\in\mathcal S_1$, $v\in\mathcal S_2$, hence $\ell_u>\ell_v$. Lemma~\ref{lem:return-properties}(iii) and distinctness then imply $k_u>k_v$.
Thus, if $i_2$ exists, $k_{i_2}\le k_{i_1}-1$. Combining \eqref{eq:suff-20} and \eqref{eq:suff-22}, including the zero-sum case, gives
\[
\alpha_j=3^{k_{i_1}-k_{n_2+j}-1}(3z\pm1+\eta),
\qquad |\eta|<\frac{D}{2(D+1)}<\frac12.
\]
Put $h=k_{n_2+j}-k_{i_1}\ge1$. On the grid $3^{-h-1}\mathbb Z$, the numerator $3z\pm1$ is not divisible by $3$, whereas the numerators of both classes $\mathbb Z+1/3$ and $\mathbb Z+2/3$ are divisible by $3$. Therefore
\begin{equation}\label{eq:suff-separation}
\|\alpha_j\|_{1/3}
\ge3^{-h-1}(1-|\eta|)>\tfrac12\,3^{-h-1}.
\end{equation}
This lower bound is uniform. By the strengthened estimate in Lemma~\ref{lem:block-growth}(ii), $i_1\in\mathcal S_1$ implies $\ell_{i_1}>n_2+1-N_1$, hence $i_1>n_2+1-N_1-c$. Let
$J=\max_n v_3(p_n)<\infty$ and $H=\max_n v_3(a_n)<\infty$. Then
\begin{equation}\label{eq:suff-order-gap}
 h=\sum_{r=i_1+1}^{n_2+j}v_3(p_r)+v_3(a_{i_1})-v_3(a_{n_2+j})
 \le (N_1+2c+1)J+H=:K.
\end{equation}
Thus both cases give $\|\alpha_j\|_{1/3}\ge\theta$ for the fixed positive constant
$\theta=\min\{1/6,\tfrac12 3^{-K-1}\}$.

The continuous function $|m_{D_0}(\alpha,\beta)|$ has a positive minimum $d>0$ on the compact subset of $[0,1]^2$ where $\|\alpha\|_{1/3}\ge\theta$. Indeed, this subset contains no zero of $m_{D_0}$, regardless of $\beta$. It follows that the product in \eqref{eq:suff-17} at $y=0$ is at least $d^c$. Set $\varepsilon=d^c/4$. The product of the masks is the Fourier transform of a probability measure supported on $[0,1]^2$, so its change under a perturbation $y$ is at most $2\pi\sqrt2\|y\|$. Choosing $\theta_0=\varepsilon/(2\pi\sqrt2)$ gives a lower bound at least $d^c-\varepsilon=3\varepsilon>\varepsilon$ whenever $\|y\|\le\theta_0$. This proves \eqref{eq:suff-17}.
\end{proof}

\begin{lem}\label{lem:tail-shift}\cite[cf. Lemma~2.6]{CDLW2024}
 Assume that $k_i\neq k_j$, $\tilde{k}_i \neq\tilde{k}_j $ for any $i>j>0$, $(k_i-k_j) \times (\tilde{k}_i-\tilde{k}_j)>0$ for all $i\ne j$, and the normalization in Section~\ref{sect.3} holds. Furthermore, assume that there exists a positive integer $n_0$ such that for any $n \geq n_0$ there exists an integer $j_n < \ell_n$ satisfying $\ell_{j_n} > \ell_n$.Consider the set $\Lambda$ defined in Lemma~\ref{lem:block-lower-bound} for $n_1,n_2\in\mathcal I$ satisfying $n_1\ge n_0+c$ and $n_2>n_1+N_1$. There are small positive constants $\varepsilon' > 0$ and $\theta_1 > 0$ such that for any $\lambda \in \Lambda$, there exists an integer vector $b_{\lambda} \in \mathbb{Z}^2$ with $b_0 = \mathbf{0}$ such that
\begin{equation}\label{eq:suff-28}
\left| \widehat{\mu_{>n_2}} \left( y + M_1^{-1} \cdots M_{n_2}^{-1}(\lambda + M_1 \cdots M_{n_2+c} b_{\lambda}) \right) \right| > \varepsilon',  \quad \forall y \in [-\theta_1, \, \theta_1]^2, \, \lambda \in \Lambda. 
\end{equation}
\end{lem}

\begin{proof}
 By Lemma~\ref{lem:tail-positive} and the observations preceding Case A (including reduction modulo $\mathbb Z^2$ and the zero shift at the origin), there are small positive constants $\varepsilon_1 > 0$ and $\theta_0 > \theta_1 > 0$ such that for any $\lambda \in \Lambda$, there exists an integer vector $b_{\lambda}$ with $b_0 = 0$ such that
\begin{equation}\label{eq:suff-29}
\left| \widehat{\mu_{>n_2+c}} \left( y + b_{\lambda} +M_1^{-1} \cdots M_{n_2+c}^{-1}\lambda  \right) \right| > \varepsilon_1, \quad \forall y \in [-\theta_1, \, \theta_1]^2. 
\end{equation}

Recall that $m_{\scalebox{0.65}{$\left\{ \begin{pmatrix} 0 \\ 0 \end{pmatrix}, \, \begin{pmatrix} 1 \\ 0 \end{pmatrix}, \, \begin{pmatrix} 0 \\ 1 \end{pmatrix} \right\}$}}$ is $\mathbb Z^2$-periodic, for any $\lambda \in \Lambda$,we have

\begin{flalign}
&\left| \widehat{\mu}_{>n_2} \left( y + M_1^{-1} \cdots M_{n_2}^{-1} (\lambda + M_1 \cdots M_{n_2+c} b_{\lambda}) \right) \right| \nonumber \\
&= \left| \widehat{\mu}_{>n_2+c} \left[ M_{n_2+1}^{-1} \cdots M_{n_2+c}^{-1} y + M_1^{-1} \cdots M_{n_2+c}^{-1}(\lambda + M_1 \cdots M_{n_2+c} b_{\lambda}) \right] \right| \nonumber \\
&\quad \cdot \prod_{j=1}^{c} \left| m_{M_{n_2+1}^{-1} \dots M_{n_2+j}^{-1} D_{n_2+j}} \left( y + M_1^{-1} \dots M_{n_2}^{-1} (\lambda + M_1 \dots M_{n_2+c} b_{\lambda}) \right) \right| \nonumber \\
&= \left| \widehat{\mu}_{>n_2+c} \left( y' + b_{\lambda} + M_1^{-1} \cdots M_{n_2+c}^{-1}\lambda \right) \right| \cdot \prod_{j=1}^{c} \left| m_{M_{n_2+1}^{-1} \dots M_{n_2+j}^{-1} D_{n_2+j}} \left( y + M_1^{-1} \dots M_{n_2}^{-1} \lambda \right) \right|.
\end{flalign}
Here $y'=M_{n_2+1}^{-1}\cdots M_{n_2+c}^{-1}y$, which stays in the same coordinate box. The integer shift disappears from every one of the first $c$ masks because, at its $j$th factor, it contributes $M_{n_2+j+1}\cdots M_{n_2+c}b_\lambda\in\mathbb Z^2$ to the mask argument. Let $\theta_0$ be the radius in Lemma~\ref{lem:block-lower-bound} and decrease $\theta_1$ further so that $\sqrt2\theta_1\le\theta_0$. Lemma~\ref{lem:block-lower-bound} then gives, with its constant $\varepsilon>0$,
\begin{equation}\label{eq:suff-31}
\prod_{j=1}^{c} \left| m_{M_{n_2+1}^{-1} \dots M_{n_2+j}^{-1} D_{n_2+j}} \left( y + M_1^{-1} \dots M_{n_2}^{-1} \lambda \right) \right|>\varepsilon
\end{equation}
Take $\varepsilon' = \varepsilon_1 \cdot \varepsilon$, $y \in [-\theta_1, \, \theta_1]^2$ the inequality 
$$
 \left| \widehat{\mu_{>n_2}} \left( y + M_1^{-1} \cdots M_{n_2}^{-1}(\lambda + M_1 \cdots M_{n_2+c} b_{\lambda}) \right) \right| > \varepsilon', \quad \forall y \in [-\theta_1, \, \theta_1]^2, \, \lambda \in \Lambda$$ follows from \eqref{eq:suff-29}, the displayed factorization, and \eqref{eq:suff-31}.The proof is complete.
\end{proof}

\par\medskip\noindent\textbf{Case B.}
\begin{proof}
 We construct a spectrum of $\mu$ using the block estimates above. The set $\mathcal{I}_1 = \{n \in \mathcal{I} : n > n_0\}$ is infinite.

We first choose $n_1\in\mathcal I_1$ with $n_1\ge n_0+c$ and define
$$\Lambda_1 = \{\mathbf{0}, c_1,-c_1\} + \{\mathbf{0}, c_2,-c_2\} + \cdots + \{\mathbf{0}, c_{n_1},-c_{n_1}\}.$$
where  $c_i$ are defined by
$$
c_i = \begin{pmatrix}
3^{k_i} \theta(p_1\cdots p_{\ell_i}) \delta_{1i} \\
3^{\tilde{k}_i} \theta(q_1\cdots q_{\ell_i})\delta_{2i}
\end{pmatrix}
 \qquad\text{for }1 \le i \le n_1.$$
Since $\mathcal I_1$ is infinite and $p_n,q_n\ge 2$, we can find a sufficiently large integer $n_2 \in \mathcal{I}_1$ such that $n_2 > n_1 + N_1$ and
$$ (M_1 M_2 \cdots M_{n_2})^{-1} \Lambda_1 \subset \left[ -\frac{\theta_1}{3^2}, \, \frac{\theta_1}{3^2} \right]^2,$$
where $N_1$ and $\theta_1$ are defined in Lemmas~\ref{lem:block-growth} and~\ref{lem:tail-shift}, 
respectively. Let $\varepsilon'$ be the constant in Lemma~\ref{lem:tail-shift} 
and $\Lambda_{1,2}$ be a spectrum of $\ast_{i=n_1+1}^{n_2} 
\delta_{M_1^{-1} M_2^{-1} \cdots M_i^{-1} D_i}$ as stated in 
Lemma~\ref{lem:block-lower-bound}, i.e.
$$\Lambda_{1,2} = \{\mathbf{0}, c_{n_1+1},-c_{n_1+1}\} + \{\mathbf{0}, c_{n_1+2},-c_{n_1+2}\} + \cdots + \{\mathbf{0}, c_{n_2},-c_{n_2}\}.$$
where
\begin{equation}\label{eq:suff-32}
c_i=(c_i^{(1)},c_i^{(2)})^{\mathrm{T}}\quad(n_1<i\le n_2),
\end{equation}
with both coordinates and the correcting signs $\tau_i$ chosen exactly as in \eqref{eq:suff-18}.

According to Lemma~\ref{lem:tail-shift}, for any $\lambda \in \Lambda_{1,2}$, there exists an integer vector $k_{1, \lambda} \in \mathbb{Z}^2$ with $k_{1, \, 0} = \mathbf{0}$ such that
$$
\left| \widehat{\mu_{>n_2}} \left( (M_1^{-1} \cdots M_{n_2}^{-1}) \gamma + M_1^{-1} \cdots M_{n_2}^{-1} (\lambda + M_1 \cdots M_{n_2+c} k_{1, \lambda}) \right) \right| > \varepsilon' 
 \quad \forall \, \gamma \in \Lambda_1, \, \lambda \in \Lambda_{1,2}.
$$

Lemma~\ref{lem:finite-spectra} (ii) and (iii) show that $\Lambda_2 := \{\gamma + \lambda + M_1 M_2 \cdots M_{n_2+c} k_{1, \, \lambda} : \gamma \in \Lambda_1, \, \lambda \in \Lambda_{1,2}\}$ is a spectrum of the probability measure $\delta_{M_1^{-1} D_1} * \delta_{M_1^{-1} M_2^{-1} D_2} * \cdots * \delta_{M_1^{-1} M_2^{-1} \cdots M_{n_2}^{-1} D_{n_2}}$. Furthermore,  Lemma~\ref{lem:U-properties}(iii) and the definitions of $U_i$ show that $U_i + M_1 M_2 \cdots M_{n_2+c} k_{1, \, \lambda} = U_i$ for all $i \le n_2$. Hence, by $k_{1, \, 0} =\mathbf{0}$ and the definitions of $\Lambda_1$ and $\Lambda_2$, we see $\Lambda_1 \subset \Lambda_2 \subset \sum_{j=1}^{n_2} (\{0\} \cup U_j\cup -U_j)$. In a word, we have
\begin{equation}\label{eq:suff-33}
\left| \widehat{\mu_{>n_2}} (M_1^{-1} \cdots M_{n_2}^{-1} \lambda) \right| > \varepsilon', \quad \forall \, \lambda \in \Lambda_2.
\end{equation}

Continuing in this way, preserving \eqref{eq:suff-difference-invariant} by the preceding observations, we can find a strictly increasing sequence $\{n_k\}_{k=1}^{\infty} \subset \mathcal{I}_1$ and $\Lambda_k$ such that the following properties \eqref{eq:suff-34}, \eqref{eq:suff-35}, \eqref{eq:suff-36} and the following claim hold.
\begin{equation}\label{eq:suff-34}
0 \in \Lambda_k \subset \Lambda_{k+1} \subset \sum_{j=1}^{n_{k+1}} (\{0\} \cup U_j), \quad k = 1, \, 2, \, \dots,
\end{equation}
\begin{equation}\label{eq:suff-35}
(M_1 M_2 \cdots M_{n_{k+1}})^{-1} \Lambda_k \subset \left[ -\frac{\theta_1}{3^{k+1}}, \, \frac{\theta_1}{3^{k+1}} \right]^2, \quad k = 1, \, 2, \, \dots,
\end{equation}
\begin{equation}\label{eq:suff-36}
\left| \widehat{\mu_{>n_k}} \left( ({M_1 M_2 \cdots M_{n_k}})^{-1}\lambda \right) \right| > \varepsilon', \quad \forall \, \lambda \in \Lambda_k, \, k = 2, \, 3, \, \dots.
\end{equation}

 \noindent\textbf{Claim.} The set $\Lambda_k$ is a spectrum of the probability measure $\delta_{M_1^{-1} D_1} * \delta_{M_1^{-1} M_2^{-1} D_2} * \cdots * \delta_{M_1^{-1} M_2^{-1} \cdots M_{n_k}^{-1} D_{n_k}}$ for all $k = 1, \, 2, \, \dots$.

Let $\Gamma = \bigcup_{k=1}^{\infty} \Lambda_k$. We shall prove $\Gamma$ is a spectrum of $\mu$.

For any $a \neq b \in \Gamma$, from \eqref{eq:suff-34} it follows that $a \neq b \in \Lambda_k$ for some $k > 0$. Hence, $a - b$ is a zero point of the Fourier transform of $\delta_{M_1^{-1} D_1} * \delta_{M_1^{-1} M_2^{-1} D_2} * \cdots * $
$\delta_{M_1^{-1} M_2^{-1} \cdots M_{n_k}^{-1} D_{n_k}}$. Hence, $\widehat{\mu}(a - b) = 0$, which implies the exponential function set $E_{\Gamma} = \{e^{2\pi i\langle\gamma,x\rangle} : \gamma \in \Gamma\}$ is an orthogonal family of $L^2(\mu)$.

Assume, on the contrary, that $\Gamma$ is not a spectrum of $\mu$. Then, Lemma~\ref{original:Q} shows that $Q_{\mu, \Gamma}(x_0) < 1$ for some $x_0 \in \mathbb{R}^2$.

Recall that $\lim_{k \to \infty} (M_1 M_2 \cdots M_{n_k})^{-1} x_0 = 0$ and $\widehat{\Phi} := \{\widehat{\mu}_{>k} : {\mu}_{>k} \in \Phi\}$ is equi-continuous. From \eqref{eq:suff-35} it follows that
\begin{equation}\label{eq:suff-37}
\beta_k := \inf_{\lambda \in \Lambda_k} |\widehat{\mu_{>n_{k+1}}} ((M_1 M_2 \cdots M_{n_{k+1}})^{-1} (\lambda + x_0))| \to 1\quad\text{as}\quad k \to \infty.
\end{equation}

Furthermore, from \eqref{eq:suff-36} it follows that there exists a positive integer $k_0\ge2$, chosen large enough that $\beta_k>0$ for $k\ge k_0$, such that for any $k \ge k_0$ and $\lambda \in \Lambda_k$, we have
\begin{equation}\label{eq:suff-38}
|\widehat{\mu_{>n_k}} ((M_1 M_2 \cdots M_{n_k})^{-1} (\lambda + x_0))| \ge \frac{1}{2}\varepsilon'.
\end{equation}

Let
\[
Q_k(x_0) = \sum_{\lambda \in \Lambda_k} |\widehat{\mu}(\lambda + x_0)|^2, \quad k = 1, \, 2, \, \dots.
\]

According to \eqref{2.1} and \eqref{eq:suff-38}, for $k \ge k_0$ we have
\begin{align}
& Q_{k+1}(x_0) - Q_k(x_0) \nonumber \\
&= \sum_{\lambda \in \Lambda_{k+1} \setminus \Lambda_k} \prod_{n=1}^{\infty} |m_{D_n}((M_1 \cdots M_n)^{-1}(\lambda + x_0))|^2 \nonumber \\
&= \sum_{\lambda \in \Lambda_{k+1} \setminus \Lambda_k} \prod_{n=1}^{n_{k+1}} |m_{D_n}((M_1 \cdots M_n)^{-1}(\lambda + x_0))|^2 |\widehat{\mu_{>n_{k+1}}}((M_1 \cdots M_{n_{k+1}})^{-1}(\lambda + x_0))|^2 \nonumber \\
&\ge \frac{1}{4}\varepsilon'^2 \sum_{\lambda \in \Lambda_{k+1} \setminus \Lambda_k} \prod_{n=1}^{n_{k+1}} |m_{D_n}((M_1 \cdots M_n)^{-1}(\lambda + x_0))|^2.
\end{align}

The above claim shows
$$
\sum_{\lambda \in \Lambda_{k+1}} \prod_{n=1}^{n_{k+1}} \left| m_{D_n}(M_1^{-1} \cdots M_n^{-1}(\lambda + x_0)) \right|^2 = 1, \quad k = 1, \, 2, \, \dots.
$$

Thus the preceding inequality implies that for any $k \ge k_0$, we have
$$
Q_{k+1}(x_0) - Q_k(x_0) \ge \frac{1}{4}\varepsilon'^2 \left( 1 - \sum_{\lambda \in \Lambda_k} \prod_{n=1}^{n_{k+1}} \left| m_{D_n}((M_1 \cdots M_n)^{-1}(\lambda + x_0)) \right|^2 \right).
$$

On the other hand, by the definition of $\beta_k$ in \eqref{eq:suff-37} for all sufficiently large $k$ (so that $\beta_k>0$), we have
\begin{align}
Q_k(x_0) &= \sum_{\lambda \in \Lambda_k} \prod_{n=1}^{\infty} |m_{D_n}((M_1 \cdots M_n)^{-1}(\lambda + x_0))|^2 \nonumber \\
&\ge \beta_k^2 \sum_{\lambda \in \Lambda_k} \prod_{n=1}^{n_{k+1}} |m_{D_n}((M_1 \cdots M_n)^{-1}(\lambda + x_0))|^2.
\end{align}

By the above inequality, we have
\[
Q_{k+1}(x_0) - Q_k(x_0) \ge \frac{1}{4}\varepsilon'^2 \left( 1 - \beta_k^{-2} Q_k(x_0) \right), \quad \forall \, k \ge k_0.
\]

Therefore, the limit property in \eqref{eq:suff-37} shows
\begin{align}
\liminf_{k \to \infty} (Q_{k+1}(x_0) - Q_k(x_0)) &\ge \frac{1}{4}\varepsilon'^2 \left( 1 - \lim_{k \to \infty} \beta_k^{-2} Q_k(x_0) \right) \nonumber \\
&= \frac{1}{4}\varepsilon'^2 (1 - Q_{\mu, \Gamma}(x_0)) > 0.
\end{align}

Together with \eqref{eq:suff-34}, the above inequalities imply
\[
1 > Q_{\mu, \Gamma}(x_0) = \lim_{k \to \infty} Q_k(x_0) \ge \sum_{k=1}^{\infty} (Q_{k+1}(x_0) - Q_k(x_0)) = +\infty,
\]
which is impossible. Hence, $\Gamma$ is a spectrum of $\mu$. This proves the converse of Theorem~\ref{thm1} in Case B and completes the sufficiency proof. 
\end{proof}

\section{Jumping digit sets}\label{sect.jumping}

In this section, let $n\geq2$ be an integer and let $0<\rho<1$. We consider the digit set
\[
D=\{0,1,\ldots,n-2,n\}
\]
and the equal-weight self-similar measure
\[
\mu_{\rho,D}=\mathop{*}_{j=1}^{\infty}\delta_{\rho^jD},
\qquad \delta_D=\frac1n\sum_{d\in D}\delta_d.
\]
The associated random series converges absolutely, and its distribution has compact support.
We characterize both the existence of an infinite orthogonal family of exponentials and the spectrality of $\mu_{\rho,D}$.

Set
\[
m_D(x)=\frac1n\sum_{d\in D}e^{2\pi i d x},
\qquad P_D(z)=\sum_{d\in D}z^d=\sum_{d=0}^{n-2}z^d+z^n.
\]
Then $nm_D(x)=P_D(e^{2\pi ix})$. Thus the real zeros of $m_D$ correspond to the roots of $P_D$ on the unit circle.
Since $P_D(1)=n\neq0$, a unit-circle root satisfies $z\neq1$, and
\[
P_D(z)=0
\iff \frac{z^{n-1}-1}{z-1}+z^n=0
\iff z^{n-1}(z^2-z+1)=1.
\]
Writing $z=e^{it}$ and taking absolute values gives
\[
1=|z^2-z+1|=|z(z+z^{-1}-1)|=|2\cos t-1|.
\]
Hence $\cos t=1$ or $\cos t=0$. The first case gives $z=1$, which has already been excluded, and the second gives $z=\pm i$.
For $z=\pm i$, we have $z^2-z+1=-z$, so the equation above reduces to $z^n=-1$.
This holds if and only if $n\equiv2\pmod4$. Consequently, the unit-circle roots of $P_D$ are exactly $\{i,-i\}$ when $n\equiv2\pmod4$, and there are no unit-circle roots otherwise.
Since $e^{2\pi ix}=\pm i$ is equivalent to $x\in\{1/4,3/4\}+\mathbb Z$, we obtain
\begin{equation}\label{eq:jumping-mask-zeros}
\mathcal Z(m_D)=
\begin{cases}
\displaystyle\frac{2\mathbb Z+1}{4},&n\equiv2\pmod4,\\[4pt]
\varnothing,&n\not\equiv2\pmod4.
\end{cases}
\end{equation}

The convolution representation gives
\[
\widehat{\mu_{\rho,D}}(\xi)=\prod_{j=1}^{\infty}m_D(\rho^j\xi).
\]
To justify that this product has no additional zeros, fix $\xi\in\mathbb R$ and use the finite iteration identity
\[
\widehat{\mu_{\rho,D}}(\xi)
=\left(\prod_{j=1}^{N}m_D(\rho^j\xi)\right)
\widehat{\mu_{\rho,D}}(\rho^N\xi).
\]
By continuity at zero, $\widehat{\mu_{\rho,D}}(\rho^N\xi)\to1$ as $N\to\infty$.
Thus the last factor is nonzero for all sufficiently large $N$, and the transform vanishes at $\xi$ if and only if some $m_D(\rho^j\xi)$ vanishes. It follows that
\begin{equation}\label{eq:jumping-fourier-zeros}
\mathcal Z(\widehat{\mu_{\rho,D}})=
\begin{cases}
\displaystyle\bigcup_{j=1}^{\infty}\rho^{-j}\frac{2\mathbb Z+1}{4},&n\equiv2\pmod4,\\[6pt]
\varnothing,&n\not\equiv2\pmod4.
\end{cases}
\end{equation}

\begin{lem}\label{lem:jumping-affine}
Let $A\subset\mathbb R$ be a finite nonempty digit set, let $\alpha\in\mathbb R\setminus\{0\}$, and let $t\in\mathbb R$.
Then $\mu_{\rho,A}$ is spectral if and only if $\mu_{\rho,\alpha A+t}$ is spectral.
More precisely, if $\Lambda$ is a spectrum of $\mu_{\rho,A}$, then $\alpha^{-1}\Lambda$ is a spectrum of $\mu_{\rho,\alpha A+t}$; see also~\cite{AHLai2023}.
\end{lem}
\begin{proof}
The random-series representation shows that
\[
\mu_{\rho,\alpha A+t}=T_\#\mu_{\rho,A},
\qquad T(x)=\alpha x+\frac{\rho t}{1-\rho}.
\]
Composition with $T$ induces a unitary map from $L^2(T_\#\mu_{\rho,A})$ onto $L^2(\mu_{\rho,A})$.
It sends the exponential of frequency $\lambda/\alpha$ to that of frequency $\lambda$ multiplied by a constant of modulus one.
Therefore both orthogonality and completeness are preserved. The converse follows by applying the same argument to $T^{-1}$.
\end{proof}

For the remainder of this section, write
\[
\beta_\rho=\mathop{*}_{j=1}^{\infty}\delta_{\rho^j\{-1/2,\,1/2\}}
\]
for the standard Bernoulli convolution with this normalization.
\begin{lem}\label{lem:jumping-bernoulli}
The following statements hold; see~\cite[Theorem~2.1]{Dai2012}.
\begin{enumerate}
\item[(i)] If $\rho=1/q$ for a positive even integer $q$, then $\beta_\rho$ is spectral.
\item[(ii)] If $\beta_\rho$ is spectral, then $\rho=(p/q)^{1/r}$ for positive integers $p,q,r$ such that $p<q$, $\gcd(p,q)=1$, $p$ is odd, and $q$ is even.
\end{enumerate}
\end{lem}

\begin{lem}\label{lem:jumping-rational}
For every $0<\rho<1$, the measure $\beta_\rho$ is spectral if and only if $\rho$ is the reciprocal of a positive even integer.
\end{lem}
\begin{proof}
The necessity follows from Dai's classification for rational and irrational contraction ratios~\cite[Theorems~1.1 and~1.2]{Dai2012}.
The sufficiency is Lemma~\ref{lem:jumping-bernoulli}(i).
\end{proof}

\begin{thm}\label{thm:jumping-spectral}
Let $n\geq2$ be an integer, let $D=\{0,1,\ldots,n-2,n\}$, and let $0<\rho<1$.
For the equal-weight self-similar measure
\[
\mu_{\rho,D}=\mathop{*}_{j=1}^{\infty}\delta_{\rho^jD},
\]
the following equivalences hold.
\begin{enumerate}
\item[(i)] The space $L^2(\mu_{\rho,D})$ contains an infinite orthogonal family of exponential functions if and only if $n\equiv2\pmod4$ and
\[
\rho=\left(\frac pq\right)^{1/r},
\]
where $p,q,r$ are positive integers satisfying $p<q$, $\gcd(p,q)=1$, $p$ odd, and $q$ even.
\item[(ii)] The measure $\mu_{\rho,D}$ is spectral if and only if $n=2$ and $\rho=1/(2k)$ for some positive integer $k$.
\end{enumerate}
\end{thm}
\begin{proof}
\noindent\textbf{(i) Necessity.}
Suppose that $E_\Lambda=\{e_\lambda:\lambda\in\Lambda\}$ is an infinite orthogonal family in $L^2(\mu_{\rho,D})$, where $e_\lambda(x)=e^{2\pi i\lambda x}$.
By translating the frequencies, we may assume $0\in\Lambda$.
The orthogonality criterion is
\[
(\Lambda-\Lambda)\setminus\{0\}
\subseteq\mathcal Z(\widehat{\mu_{\rho,D}}).
\]
In particular, $\Lambda\setminus\{0\}\subseteq\mathcal Z(\widehat{\mu_{\rho,D}})$.
Since there are distinct frequencies, the Fourier zero set is nonempty, so \eqref{eq:jumping-fourier-zeros} implies $n\equiv2\pmod4$.

To apply the Bernoulli convolution classification, define
\[
\nu_\rho=\mathop{*}_{j=1}^{\infty}\delta_{\rho^j\{-1,1\}}.
\]
This is the normalization used by Hu--Lau~\cite{HL2008}. Its Fourier transform and zero set are
\[
\widehat\nu_\rho(\xi)=\prod_{j=1}^{\infty}\cos(2\pi\rho^j\xi),
\qquad
\mathcal Z(\widehat\nu_\rho)
=\bigcup_{j=1}^{\infty}\rho^{-j}\frac{2\mathbb Z+1}{4}
=\mathcal Z(\widehat{\mu_{\rho,D}}).
\]
Therefore the same frequency set is orthogonal for $\mu_{\rho,D}$ if and only if it is orthogonal for $\nu_\rho$.
Hu--Lau's classification of infinite orthogonal exponential families~\cite[Theorem~1.2]{HL2008} yields $\rho=(p/q)^{1/r}$ with $p$ odd and $q$ even.
Reducing the fraction preserves these parities; thus we may take $\gcd(p,q)=1$, and $0<\rho<1$ gives $p<q$.
Only orthogonality is transferred here; equality of Fourier zero sets alone does not imply equality of spectrality.

\medskip
\noindent\textbf{(i) Sufficiency.}
Suppose that the stated conditions hold and set
\[
\Lambda=\{0\}\cup\{q^j/4:j\geq1\}.
\]
Since $q\geq2$, these frequencies are distinct and $\Lambda$ is infinite.
Using $\rho^r=p/q$, for $j>i\geq1$ we obtain
\[
\frac{q^j-q^i}{4}
=\rho^{-ri}\frac{p^i(q^{j-i}-1)}4
\in\mathcal Z(\widehat{\mu_{\rho,D}}),
\]
because $p^i(q^{j-i}-1)$ is odd. Differences from the zero frequency also satisfy
\[
\frac{q^j}{4}=\rho^{-rj}\frac{p^j}{4}
\in\mathcal Z(\widehat{\mu_{\rho,D}}).
\]
The zero set is symmetric about the origin, so negative frequency differences are covered as well.
Hence every nonzero difference of frequencies in $\Lambda$ is a Fourier zero.
Since $\mu_{\rho,D}$ is a probability measure, each exponential has norm one, and $E_\Lambda$ is an infinite orthonormal family.

\medskip
\noindent\textbf{(ii) Necessity.}
Let $n\geq2$ be an integer and $0<\rho<1$. Suppose that the equal-weight self-similar measure
\[
\mu=\mu_{\rho,D}=\mathop{*}_{j=1}^{\infty}\delta_{\rho^jD},
\qquad D=\{0,1,\ldots,n-2,n\},
\]
is spectral with spectrum $\Lambda$. By translating the spectrum, we may assume that $0\in\Lambda$.
We use the Radon--Nikodym derivative method from the proof of Theorem~1.1 of Liu--Zhou~\cite{LZ2026} to show that $n=2$, and then determine $\rho$.

The preceding calculation of the Fourier zero set gives
\[
\mathcal Z(\widehat\mu)=
\begin{cases}
\displaystyle\bigcup_{j=1}^{\infty}\rho^{-j}\frac{2\mathbb Z+1}{4},
& n\equiv2\pmod4,\\[6pt]
\varnothing,&n\not\equiv2\pmod4.
\end{cases}
\]
The independent random-series representation yields
\[
\operatorname{Var}(\mu)
=\sum_{j=1}^{\infty}\rho^{2j}\operatorname{Var}(\delta_D)
=\frac{\rho^2}{1-\rho^2}\operatorname{Var}(\delta_D)>0.
\]
Thus $\mu$ is not a point mass, and $L^2(\mu)$ has dimension at least two. Consequently, $\Lambda$ contains at least two distinct frequencies. Since
\[
(\Lambda-\Lambda)\setminus\{0\}\subseteq\mathcal Z(\widehat\mu),
\]
the Fourier zero set is nonempty, and hence $n\equiv2\pmod4$.

Suppose, towards a contradiction, that $n>2$. Then $n=4\ell+2$ for some integer $\ell\geq1$.
Define the tail measure and the first-level branch measures by
\[
\tau=\mathop{*}_{j=2}^{\infty}\delta_{\rho^jD},
\qquad \nu_d=\delta_{\rho d}*\tau\quad(d\in D).
\]
The convolution representation of $\mu$ implies
\[
\mu=\frac1n\sum_{d\in D}\nu_d.
\]
Each $\nu_d$ is a positive probability measure, so $\nu_d(E)\leq n\mu(E)$ for every Borel set $E\subseteq\mathbb R$.
Therefore $\nu_d\ll\mu$, and the Radon--Nikodym theorem gives
\[
h_d=\frac{d\nu_d}{d\mu},
\qquad 0\leq h_d(x)\leq n\quad\text{for $\mu$-almost every $x$}.
\]
These are densities with respect to $\mu$, not with respect to Lebesgue measure; no disjointness assumption on the branch supports is required.
Since $n\geq6$, both $2$ and $n$ belong to $D$. Set
\[
F(x)=\frac1n\bigl(h_2(x)-h_n(x)\bigr).
\]
The boundedness of the densities implies $F\in L^\infty(\mu)\subseteq L^2(\mu)$.

We first show that $F$ is nonzero in $L^2(\mu)$. All the measures involved have compact support and hence finite first moments. Write
\[
m_\tau=\int_{\mathbb R}x\,d\tau(x).
\]
Since $\nu_d=\delta_{\rho d}*\tau$, we have
\[
\int_{\mathbb R}x\,d\nu_d(x)=\rho d+m_\tau.
\]
It follows from the definition of $h_d$ that
\begin{align*}
\int_{\mathbb R}xF(x)\,d\mu(x)
&=\frac1n\left(\int_{\mathbb R}x\,d\nu_2(x)
-\int_{\mathbb R}x\,d\nu_n(x)\right)\\
&=\frac1n\bigl(2\rho+m_\tau-n\rho-m_\tau\bigr)\\
&=\frac{\rho(2-n)}n\neq0.
\end{align*}
Consequently, $F\neq0$ in $L^2(\mu)$.

We next prove that $F$ is orthogonal to every spectral exponential.
Using the Fourier transform convention
\[
\widehat\sigma(t)=\int_{\mathbb R}e^{2\pi itx}\,d\sigma(x),
\qquad e_\lambda(x)=e^{2\pi i\lambda x},
\]
we obtain, for every $\lambda\in\Lambda$,
\begin{align*}
\langle F,e_\lambda\rangle_{L^2(\mu)}
&=\int_{\mathbb R}F(x)e^{-2\pi i\lambda x}\,d\mu(x)\\
&=\frac1n\left(\int_{\mathbb R}e^{-2\pi i\lambda x}\,d\nu_2(x)
-\int_{\mathbb R}e^{-2\pi i\lambda x}\,d\nu_n(x)\right)\\
&=\frac1n\left(e^{-2\pi i(2\rho)\lambda}
-e^{-2\pi i(n\rho)\lambda}\right)\widehat\tau(-\lambda).
\end{align*}
If $\lambda=0$, the exponential difference is zero.
If $\lambda\in\Lambda\setminus\{0\}$, then orthogonality and $0\in\Lambda$ imply $\widehat\mu(\lambda)=0$.
Hence there exist an integer $j\geq1$ and an odd integer $a\in2\mathbb Z+1$ such that
\[
\lambda=\frac{a\rho^{-j}}4.
\]
If $j\geq2$, then
\[
m_D(-\rho^j\lambda)=m_D(-a/4)=0.
\]
This is a factor of
\[
\widehat\tau(-\lambda)=\prod_{s=2}^{\infty}m_D(-\rho^s\lambda),
\]
so $\widehat\tau(-\lambda)=0$ and $\langle F,e_\lambda\rangle_{L^2(\mu)}=0$.
If $j=1$, then $\rho\lambda=a/4$. Since $n-2=4\ell$,
\[
e^{-2\pi i(n-2)\rho\lambda}
=e^{-2\pi i(4\ell)a/4}=e^{-2\pi i\ell a}=1.
\]
Thus $e^{-2\pi i(n\rho)\lambda}=e^{-2\pi i(2\rho)\lambda}$, and the exponential difference again vanishes.
We have therefore shown that
\[
\langle F,e_\lambda\rangle_{L^2(\mu)}=0
\qquad\text{for every $\lambda\in\Lambda$}.
\]
Since $\Lambda$ is a spectrum of $\mu$, the family $\{e_\lambda:\lambda\in\Lambda\}$ is a complete orthonormal basis of $L^2(\mu)$.
It follows that $F=0$ in $L^2(\mu)$, contradicting the nonzero first-moment calculation above.
Hence $n>2$ is impossible, and $n=2$.

Now $D=\{0,2\}$. For the standard Bernoulli convolution $\beta_\rho$ defined above, the identity
\[
\{0,2\}=2\{-1/2,1/2\}+1
\]
and the random-series representation give
\[
\mu_{\rho,\{0,2\}}=T_\#\beta_\rho,
\qquad T(x)=2x+\frac{\rho}{1-\rho},
\]
where $T_\#\beta_\rho$ denotes the pushforward of $\beta_\rho$ under $T$.
By Lemma~\ref{lem:jumping-affine}, invertible affine transformations preserve spectrality, so $\beta_\rho$ is spectral.
Dai's classification for both rational and irrational contraction ratios~\cite[Theorems~1.1 and~1.2]{Dai2012} therefore implies
\[
\rho=\frac1{2k}\qquad\text{for some positive integer $k$}.
\]
This proves the necessity of (ii).

\medskip
\noindent\textbf{(ii) Sufficiency.}
Suppose that $n=2$ and $\rho=1/(2k)$ for a positive integer $k$.
By Lemma~\ref{lem:jumping-bernoulli}(i), the standard Bernoulli convolution $\beta_\rho$ is spectral.
Since
\[
D=\{0,2\}=2\{-1/2,1/2\}+1,
\]
Lemma~\ref{lem:jumping-affine} implies that $\mu_{\rho,D}$ is spectral as well.
This proves (ii).
\end{proof}

\end{sloppypar}
\ifPDFTeX\end{CJK*}\fi
\end{document}